\documentclass[a4paper,11pt]{amsart}

\title{On the cohomology of neat subgroups of arithmetic hyperbolic Coxeter groups}
\author{William Bock }
\date{September 2026}
\thanks{The author was funded by the Deutsche Forschungsgemeinschaft (DFG, German Research Foundation) - Project-ID - 491392403 TRR 358.}

\usepackage[T1]{fontenc}
\usepackage[utf8]{inputenc}
\usepackage[english]{babel}

\usepackage{amsmath, bm}
\usepackage{amsfonts}
\usepackage{amssymb}
\usepackage{mathtools}
\usepackage{amsthm}
\usepackage[backend=biber,style=alphabetic,]{biblatex}

\usepackage{ytableau,tikz,varwidth, hyperref, amssymb, mathscinet,mathtools, amsthm}
\usetikzlibrary{calc, decorations,matrix,positioning}
\usepackage[left=1in,right=1in]{geometry}
\usepackage{enumerate, multirow}
\usepackage[shortlabels]{enumitem}
\usepackage[all,cmtip]{xy}
\usepackage{caption}
\usepackage{diagbox}
\usepackage{subcaption}
\usepackage{tikz-cd}
\usepackage{mathrsfs}
\usepackage[normalem]{ulem} 
\usepackage{comment}

\usepackage{booktabs}
\usepackage{graphicx}

\DeclareFontShape{OMX}{cmex}{m}{b}{<-> cmexb10}{}
\SetSymbolFont{largesymbols}{bold}{OMX}{cmex}{m}{b}

\usepackage{tikz}
\usetikzlibrary{matrix,arrows,calc,cd, babel, patterns}
\usetikzlibrary{decorations.pathreplacing}
\usepackage{fullpage}
\usepackage{xcolor}

\usepackage{hyperref}
\newcommand{\overbar}[1]{\mkern 1.5mu\overline{\mkern-1.5mu#1\mkern-1.5mu}\mkern 1.5mu}
\newcommand{\NN}{\mathbb{N}}			
\newcommand{\ZZ}{\mathbb{Z}}			
\newcommand{\QQ}{\mathbb{Q}}			
\newcommand{\RR}{\mathbb{R}}			
 
\newcommand{\HH}{\mathbb{H}} 
\newcommand{\FF}{\mathbb{F}}

\newcommand{\X}{\mathbb{X}}

\newtheorem{The}{Theorem}[section]

\newtheorem{Def}[The]{Definition}
\newtheorem{Lem}[The]{Lemma}
\newtheorem{Prop}[The]{Proposition}
\newtheorem{Cor}[The]{Corollary}

\DeclareMathOperator{\disc}{disc}

\DeclareMathOperator{\Stab}{Stab}

\DeclareMathOperator{\Id}{Id}

\DeclareMathOperator{\Fix}{Fix}
\DeclareMathOperator{\Orth}{O}
\DeclareMathOperator{\Isom}{Isom}

\tikzset{
    vertex/.style={circle,fill=black,inner sep=1.8pt},
    edge/.style={thick}
}
 
\tikzset{
  cox/.style={
    thick,
    cdot/.style={circle, fill=black, inner sep=0pt, minimum size=3.2pt},
    lab/.style={midway, above, font=\scriptsize, inner sep=1.4pt},
    par/.style={double distance=1.3pt, line width=0.55pt},
    bridge/.style={preaction={draw=white, line width=3.6pt}},
    ultra/.style={line width=1.1pt, dash pattern=on 0pt off 2.2pt, line cap=round}},
  small/.style={
    line width=0.6pt,
    cdot/.style={circle, fill=black, inner sep=0pt, minimum size=2.4pt},
    par/.style={double distance=0.95pt, line width=0.42pt},
    ultra/.style={line width=0.85pt, dash pattern=on 0pt off 1.7pt, line cap=round}},
}
\newcommand{\cxd}[2][5.2mm]{%
  \begin{tikzpicture}[cox, x=#1, y=#1,
      baseline={([yshift=-.6ex]current bounding box.center)}]
    #2
  \end{tikzpicture}%
}
\newcommand{\cxds}[2][3.5mm]{%
  \begin{tikzpicture}[cox, small, x=#1, y=#1,
      baseline={([yshift=-.6ex]current bounding box.center)}]
    #2
  \end{tikzpicture}%
}
\newcommand{\cx}[1]{%
  \begin{tikzpicture}[
      baseline={([yshift=-.6ex]current bounding box.center)},
      x=5.2mm, y=5.2mm, thick,
      cdot/.style={circle, fill=black, inner sep=0pt, minimum size=3.2pt},
      par/.style={double distance=1.3pt, line width=0.55pt},
      bridge/.style={preaction={draw=white, line width=3.6pt}},
      lab/.style={midway, above, font=\scriptsize, inner sep=1.4pt},
      cont/.style={dashed, dash pattern=on 1pt off 1.6pt}]
    #1
  \end{tikzpicture}%
}
\bibliography{references}

\begin{document}

\maketitle
\begin{abstract}
  We study the cohomology of noncompact arithmetic hyperbolic manifolds associated with 2-reflective lattices. Our approach relates the cohomology classes of totally geodesic submanifolds to the combinatorics of the corresponding Coxeter diagrams. Using the recent description of conjugacy classes of involutions in Coxeter groups, we establish a combinatorial criterion for the nonvanishing of certain special cycles in prescribed congruence covers. We use this criterion to obtain explicit lower bounds for the Betti numbers of these manifolds.
\end{abstract}
\section*{Introduction}
Let $L$ be a lattice of signature $(n, 1)$, $\Gamma\subset O^+(L)$ a neat subgroup, and $X_\Gamma=\HH^n/\Gamma$ the associated (possibly noncompact) arithmetic hyperbolic manifold of finite volume.
Over the last 50 years, a lot of work has been done to construct cohomology classes for these spaces from their totally geodesic submanifolds. We briefly describe how this is usually done. Let $\underbar{x}=\{x_1,\dots, x_k\}\subset L_\QQ$ be linearly independent vectors spanning a positive definite subspace $\langle \underbar{x}\rangle_\QQ\subset L_\QQ$. Then there is an associated totally geodesic subspace
$H_{\underbar{x}}\subset \HH^n$ of codimension $k$ which projects to an embedded \emph{geometric cycle}
\[Y_{\underbar{x}}\coloneqq H_{\underbar{x}}/\Gamma_{\underbar{x}}\subset X_\Gamma.\]

To show nonvanishing of the fundamental class $[Y_{\underbar{x}}]\in H^k(X_\Gamma;\QQ)$, one now usually proceeds by constructing a second cycle $Y_{\underbar{z}}\subset X_\Gamma$ of complementary dimension, such that $H_{\underbar{y}}$ and $H_{\underbar{z}}$ meet transversally. Then, one finds a finite-index normal subgroup $\Gamma'\subset \Gamma$, such that the cycles $Y_{\underbar{x}}'$, $Y_{\underbar{z}}'$ intersect in exactly one point. If at least one of the cycles is compact, this implies that the \emph{intersection product} 
\[ H^k(X_{\Gamma'};\QQ)\times H^{n-k}_c(X_{\Gamma'})\to \QQ\]
of $[Y_{\underbar{x}}']$ and $[Y_{\underbar{z}}']$ is nonzero, so both classes must be nonzero. This is the approach taken in \cite{Millson-betti}, \cite{Millson-Raghunathan}, \cite{Rohlfs-Schwermer} and \cite{xue1992betti}, to name a few. Note that this approach only proves nonvanishing \emph{after passing to a finite covering of} $X_\Gamma$. For example, Millson proves nonvanishing of $b_1$ for the congruence subgroups $\Gamma[p, q]$, but provides little information about the larger group $\Gamma[p]$.

If $Y_{\underbar{x}}$ is noncompact, there is another way to show nonvanishing of the class $[Y_{\underbar{x}}]$, used by Funke-Millson in \cite{funke-millson1}. Recall that the Borel-Serre compactification $\overbar{X_\Gamma}$ constructed in \cite{Borel-Serre}, is, at least set-theoretically, obtained by adjoining finitely many tori $\{T_c\}_{c\in \mathcal{C}_\Gamma}$ to $X_\Gamma$, where $\mathcal{C}_\Gamma$ is the set of \emph{cusps} of $X_\Gamma$. Then, one has the \emph{restriction map}
\[r:H^k(\overbar{X_\Gamma};\QQ)\to H^k(\partial X_\Gamma;\QQ),\]
which maps $[Y_{\underbar{x}}]$ to $[\partial Y_{\underbar{x}}]$. Since 
\[\partial X_\Gamma=\bigsqcup_{c\in \mathcal{C}_\Gamma} T_c,\]
the class of $[\partial Y_{\underbar{x}}]$ decomposes as a sum
\[[\partial Y_{\underbar{x}}]=\sum_{c\in \mathcal{C}_\Gamma}[\partial Y_{\underbar{x}}\cap T_c]\in \bigoplus_{c\in \mathcal{C}_\Gamma} H^k(T_c;\QQ),\]
and it suffices to prove nonvanishing for one of the classes $[\partial Y_{\underbar{x}}\cap T_c]$. Again, one can often guarantee nonvanishing of these classes by passing to a finite cover of $X_\Gamma$, where one of these classes is nonzero.

The goal of this article is, roughly, to remove the need for passing to a finite cover in the following special case: Assume that $O^+(L)$ contains a finite-index reflection group $W$, generated by reflections in vectors of norm $2$ (we say that $L$ is \emph{$2$-reflective}). The hyperbolic manifolds arising from torsion free subgroups of $W$ were first investigated by Vinberg in \cite{Vinbergexamples}, who proved nonvanishing of the first Betti number for a number of examples using group-theoretic techniques. We will focus on the group \[\Gamma\coloneqq \Gamma[p]\cap W,\] which is the intersection of $W$ with the congruence subgroup of level $p$ for some odd prime $p$ not dividing the discriminant of $L$. Since the quotient $\Gamma[p]/\Gamma$ admits an explicit description in terms of $W$, our results can also be applied to the full congruence subgroup $\Gamma[p]$. For the sake of exposition, we restrict ourselves to the case of $\Gamma$ here.

The group $W$ is a Coxeter group with an associated Coxeter diagram $D$ (obtained from choosing a set of simple positive roots in $L$), from which one can read off the fundamental domain for $W$. This fundamental domain is a hyperbolic polytope of finite volume with faces corresponding to spherical subdiagrams $I$ of $D$ and ideal vertices corresponding to maximal affine subdiagrams $\tilde{P}\subset D$. In this case, we have a natural collection of geometric cycles arising from spherical subdiagrams $I\subset D$. For such a subdiagram, the subspace \[\langle I\rangle \coloneqq \langle r:r\in I\rangle_\QQ\subset L_\QQ\] is positive definite, so there is an associated geometric cycle $Y_I\subset X_\Gamma$ which we call a \emph{Coxeter cycle}.

If $I$ is contained in a maximal affine subdiagram $\tilde{P}\subset D$, the Coxeter cycle $Y_I$ is noncompact, since it contains the ideal vertex associated to $\tilde{P}$, and we may hope to describe the intersection $\partial Y_I\cap T_{\tilde{P}}$ with the corresponding boundary torus $T_{\tilde{P}}$ in terms of the combinatorics of the diagram $D$. Since each connected component of the intersection is a rational subtorus of $T_c$ with nonzero fundamental class, it suffices to show that $\partial Y_I\cap T_{\tilde{P}}$ is connected.

We obtain such a description in the case that $I$ is a disjoint union of diagrams of types $A_1$, $D_{2n}$, $E_7$ and $E_8$. For such a subdiagram (which we call an \emph{inc-type coclique}), the group $W_I$ contains a central involution $w_I$ acting by $-\Id$ on $\langle I\rangle$ and trivially on $\langle I\rangle^\perp$. 
In this case, we can use the recent classification of conjugacy classes of involutions in Coxeter groups by Reimann-Santos Rego-Schwer-Varghese in \cite{Reimann_2025} in terms of the \emph{k-odd graph} $D^{(k)}$ associated to the Coxeter diagram $D$. This is a purely combinatorial object, whose vertices are the rank $k$ inc-type cocliques contained in $D$. The inclusion $\tilde{P}\subset D$ induces maps $\tilde{P}^{(k)}\to \tilde{D}^{(k)}$, mapping the connected component of $\tilde{P}^{(k)}$ which contains $I$ to the connected component of $D^{(k)}$ containing $I$. Our first main result is the following nonvanishing criterion for the Coxeter cycle $Y_I$.
\begin{The}
        Let $I\subset \tilde{P}\subset D$ be an inc-type coclique of rank $k$, and let $D^{(k)}_I\subset D^{(k)}$ be the connected component containing $I$. If $D_I^{(k)}$ contains exactly one connected component of $\tilde{P}^{(k)}$, then $[Y_I\cap T_{\tilde{P}}]$ is connected. In particular, the class $[Y_I]\in H^k(X_\Gamma;\QQ)$ is nonzero.
\end{The}
As a corollary of the proof, we also obtain lower bounds for the dimension of the image of the composition 
\[\pi_{\tilde{P}}\circ r:H^k(X_\Gamma;\QQ)\to H^k(T_{\tilde{P}};\QQ),\]
where $\pi_{\tilde{P}}:\bigoplus_c H^k(T_c;\QQ)\to H^k(T_{\tilde{P}};\QQ)$ is the canonical projection.

Once we have such a nonzero class $[Y_I]$, the next natural step is to estimate the dimension of the space
\[U_I\coloneqq\langle[w\cdot Y_I]: w\in W\rangle_\QQ\subset H^k(X_\Gamma;\QQ)\]
spanned by all of its translates. In the compact case, this was done by Xue in \cite{xue1992betti}, using the intersection pairing. In contrast, we use the restriction map to give a lower bound for the dimension. This is the content of our second main Theorem.

\begin{The}
    Let $I\subset D$ be an inc-type coclique of rank $k$, $\tilde{P}\subset D$ a maximal affine subdiagram containing $I$. Assume that the sublattice $L_I=\langle I\rangle^\perp$ is $2$-reflective. Then there is a constant $c_I$ depending only on $I$, $\tilde{P}$ and $D$, such that 
    \[b_k(X_\Gamma)\geq\dim(\langle[w\cdot Y_I]: w\in W\rangle_\QQ)\geq c_I\cdot p^{k(2n-k-1)/2}+ \text{ lower order terms}.\]
\end{The}

We briefly sketch how we obtain this lower bound. Let $c_Y$ denote the number of cusps in $Y_I$ which can lie inside a $W$-translate of the cusp associated to $\tilde{P}$. Similarly, let $c_X$ denote the number of $W$-translates of this cusp in $X_\Gamma$. We proceed inductively. If $c_Y< c_X$, there is an element $w\in W$ such that $w\cdot T_{\tilde{P}}$ does not meet $Y_I$. This implies that $[Y_I]$ and $w[Y_I]$ are linearly independent. Now, assume we have found $m$ linearly independent cycles \[[Y_I], \dots ,[w_{m-1}Y_I]\in H^k(X_\Gamma;\QQ)\] in this way. Then, as long as $mc_Y< c_X$, we can repeat this process to find a new translate, linearly independent of the other cycles. Thus, the dimension of $\text{im}(r)$ is at least $c_X/c_Y$. We then use the strong approximation theorem of Kneser \cite{Kneser1966} together with Brink-Howletts description in \cite{Brink1999} of the normalizer of $W_I$ in $W$ to compute the values of $c_X$ and $c_Y$ explicitly.

We finish by applying these results to the $2$-reflective lattices $H\oplus E_8$ and $\langle 2\rangle\oplus H\oplus E_8^2$ arising in the study of moduli spaces of lattice-polarized K3 surfaces, obtaining explicit (nonzero) lower bounds for the Betti numbers for all congruence subgroups $\Gamma[p]\subset O^+(L)$, where $p\geq 3$. In particular, we show that the Betti numbers of $X_\Gamma$ are all nonzero in these cases.
\begin{Prop}
    Let $L$ be one of the lattices $H\oplus E_8$ or $\langle 2\rangle \oplus H\oplus E_8^2$. Let $W_L\subset O^+(L)$ be the subgroup generated by reflections in vectors of norm $2$, and set 
    \[\Gamma\coloneqq \ker(W_L\to O(L/pL))\]
    for some prime $p\geq 3$. Then, for $X_\Gamma\coloneqq \HH^n/\Gamma$, we have 
    \[b_i(X_\Gamma)>0\] for all  $0\leq i < rk(L)-1$.
\end{Prop}

The article is divided into five sections. In section $1$, we introduce some basic notions for Coxeter
groups and recall the classification of involutions in Coxeter groups from \cite{Reimann_2025}. Section $2$
introduces the basics of nonabelian cohomology, which is the main technical tool. In Section $3$, we introduce Coxeter cycles and describe the Borel-Serre boundary of $X_\Gamma$ in terms of the Coxeter diagram $D$ of $W$. Section 4 contains the proofs of the two main theorems stated above. Finally, the results are applied to the lattices $H\oplus E_8$ and $\langle 2\rangle\oplus H\oplus E_8^2$ in section $5$.

\subsection*{AI Disclosure}
The author used AI to generate the tables of Coxeter diagrams in section $1$ and the tables in section $5$.
\section{Coxeter Groups}
\subsection{Notation}
We follow \cite{Humphreys_1990} for the basics of Coxeter groups. A \emph{Coxeter group} is a group $W$  which admits a presentation of the form
\[W=\langle S: (s_is_j)^{m_{ij}}=e.\rangle\]
for some symmetric matrix $(m_{ij})_{ij}$ with values in $ \NN_{\geq 2}\cup \{\infty\}$. The \emph{rank} of $(W, S)$ is $|S|$. This information is encoded in a \emph{Coxeter diagram} $D\coloneqq D(W,S)$, which is a labeled graph with vertex set $S$ and edges $e(s_i, s_j)$ labeled $m_{ij}$ whenever $m_{ij}> 2$. When drawing Coxeter diagrams, we omit the edge labels for $m_{ij}=3$. By a \emph{subdiagram} of $D$ we always mean a full subgraph.

\begin{figure}[htbp]
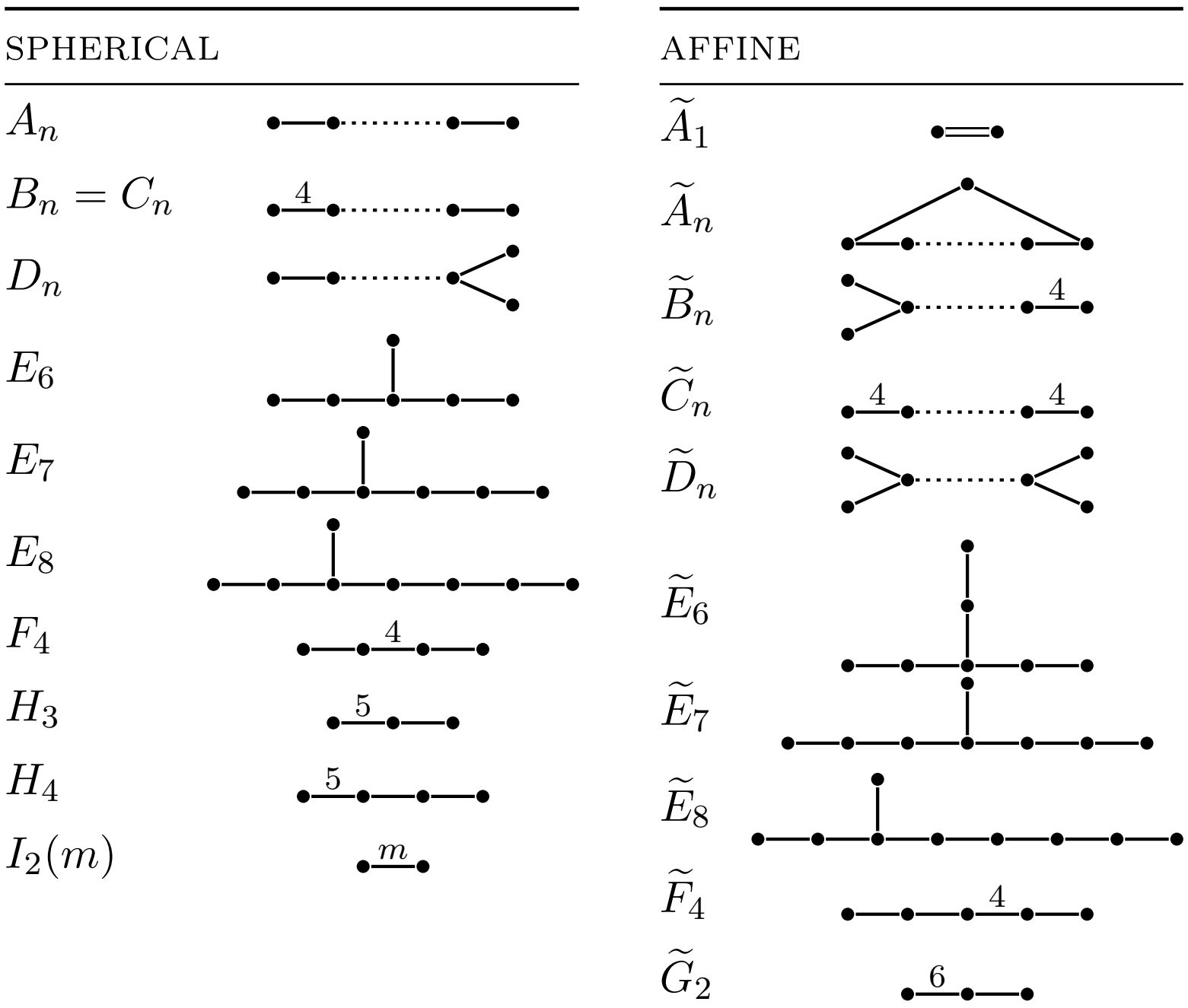

  \centering
  \setlength{\tabcolsep}{4pt}
  \begin{tabular}{@{}c@{\hspace{7mm}}c@{}}

  \begin{tabular}[t]{@{}l c@{}}
    \toprule
    \multicolumn{2}{@{}l}{\textsc{spherical}} \\
    \midrule

    $A_n$ & \cx{
      \node[cdot](a) at (0,0){};
      \node[cdot](b) at (1,0){};
      \node[cdot](c) at (3,0){};
      \node[cdot](d) at (4,0){};
      \draw (a)--(b); \draw[cont] (b)--(c); \draw (c)--(d);
    } \\[1.1ex]

    $B_n = C_n$ & \cx{
      \node[cdot](a) at (0,0){};
      \node[cdot](b) at (1,0){};
      \node[cdot](c) at (3,0){};
      \node[cdot](d) at (4,0){};
      \draw (a)--(b) node[lab]{$4$};
      \draw[cont] (b)--(c); \draw (c)--(d);
    } \\[1.1ex]

    $D_n$ & \cx{
      \node[cdot](a) at (0,0){};
      \node[cdot](b) at (1,0){};
      \node[cdot](c) at (3,0){};
      \node[cdot](e) at (4,0.45){};
      \node[cdot](f) at (4,-0.45){};
      \draw (a)--(b); \draw[cont] (b)--(c);
      \draw (c)--(e); \draw (c)--(f);
    } \\[1.5ex]

    $E_6$ & \cx{
      \foreach \i in {0,...,4} {\node[cdot](n\i) at (\i,0){};}
      \node[cdot](t) at (2,1){};
      \draw (n0)--(n1)--(n2)--(n3)--(n4);
      \draw (n2)--(t);
    } \\[1.5ex]

    $E_7$ & \cx{
      \foreach \i in {0,...,5} {\node[cdot](n\i) at (\i,0){};}
      \node[cdot](t) at (2,1){};
      \draw (n0)--(n1)--(n2)--(n3)--(n4)--(n5);
      \draw (n2)--(t);
    } \\[1.5ex]

    $E_8$ & \cx{
      \foreach \i in {0,...,6} {\node[cdot](n\i) at (\i,0){};}
      \node[cdot](t) at (2,1){};
      \draw (n0)--(n1)--(n2)--(n3)--(n4)--(n5)--(n6);
      \draw (n2)--(t);
    } \\[1.5ex]

    $F_4$ & \cx{
      \foreach \i in {0,...,3} {\node[cdot](n\i) at (\i,0){};}
      \draw (n0)--(n1);
      \draw (n1)--(n2) node[lab]{$4$};
      \draw (n2)--(n3);
    } \\[1.1ex]

    $H_3$ & \cx{
      \foreach \i in {0,...,2} {\node[cdot](n\i) at (\i,0){};}
      \draw (n0)--(n1) node[lab]{$5$};
      \draw (n1)--(n2);
    } \\[1.1ex]

    $H_4$ & \cx{
      \foreach \i in {0,...,3} {\node[cdot](n\i) at (\i,0){};}
      \draw (n0)--(n1) node[lab]{$5$};
      \draw (n1)--(n2)--(n3);
    } \\[1.1ex]

    $I_2(m)$ & \cx{
      \node[cdot](a) at (0,0){};
      \node[cdot](b) at (1,0){};
      \draw (a)--(b) node[lab]{$m$};
    } \\
  \end{tabular}

  &

  \begin{tabular}[t]{@{}l c@{}}
    \toprule
    \multicolumn{2}{@{}l}{\textsc{affine}} \\
    \midrule

    $\widetilde{A}_1$ & \cx{
      \node[cdot](a) at (0,0){};
      \node[cdot](b) at (1,0){};
      \draw[par, bridge] (a)--(b) node[lab]{};
    } \\[1.1ex]

    $\widetilde{A}_n$ & \cx{
      \node[cdot](a) at (0,0){};
      \node[cdot](b) at (1,0){};
      \node[cdot](c) at (3,0){};
      \node[cdot](d) at (4,0){};
      \node[cdot](t) at (2,1){};
      \draw (a)--(b); \draw[cont] (b)--(c); \draw (c)--(d);
      \draw (a)--(t); \draw (t)--(d);
    } \\[1.7ex]

    $\widetilde{B}_n$ & \cx{
      \node[cdot](u) at (0,0.45){};
      \node[cdot](v) at (0,-0.45){};
      \node[cdot](b) at (1,0){};
      \node[cdot](c) at (3,0){};
      \node[cdot](d) at (4,0){};
      \draw (u)--(b); \draw (v)--(b);
      \draw[cont] (b)--(c);
      \draw (c)--(d) node[lab]{$4$};
    } \\[1.7ex]

    $\widetilde{C}_n$ & \cx{
      \node[cdot](a) at (0,0){};
      \node[cdot](b) at (1,0){};
      \node[cdot](c) at (3,0){};
      \node[cdot](d) at (4,0){};
      \draw (a)--(b) node[lab]{$4$};
      \draw[cont] (b)--(c);
      \draw (c)--(d) node[lab]{$4$};
    } \\[1.1ex]

    $\widetilde{D}_n$ & \cx{
      \node[cdot](u) at (0,0.45){};
      \node[cdot](v) at (0,-0.45){};
      \node[cdot](b) at (1,0){};
      \node[cdot](c) at (3,0){};
      \node[cdot](x) at (4,0.45){};
      \node[cdot](y) at (4,-0.45){};
      \draw (u)--(b); \draw (v)--(b);
      \draw[cont] (b)--(c);
      \draw (c)--(x); \draw (c)--(y);
    } \\[1.7ex]

    $\widetilde{E}_6$ & \cx{
      \foreach \i in {0,...,4} {\node[cdot](n\i) at (\i,0){};}
      \node[cdot](t) at (2,1){};
      \node[cdot](tt) at (2,2){};
      \draw (n0)--(n1)--(n2)--(n3)--(n4);
      \draw (n2)--(t)--(tt);
    } \\[2.3ex]

    $\widetilde{E}_7$ & \cx{
      \foreach \i in {0,...,6} {\node[cdot](n\i) at (\i,0){};}
      \node[cdot](t) at (3,1){};
      \draw (n0)--(n1)--(n2)--(n3)--(n4)--(n5)--(n6);
      \draw (n3)--(t);
    } \\[1.7ex]

    $\widetilde{E}_8$ & \cx{
      \foreach \i in {0,...,7} {\node[cdot](n\i) at (\i,0){};}
      \node[cdot](t) at (2,1){};
      \draw (n0)--(n1)--(n2)--(n3)--(n4)--(n5)--(n6)--(n7);
      \draw (n2)--(t);
    } \\[1.7ex]

    $\widetilde{F}_4$ & \cx{
      \foreach \i in {0,...,4} {\node[cdot](n\i) at (\i,0){};}
      \draw (n0)--(n1)--(n2);
      \draw (n2)--(n3) node[lab]{$4$};
      \draw (n3)--(n4);
    } \\[1.1ex]

    $\widetilde{G}_2$ & \cx{
      \foreach \i in {0,...,2} {\node[cdot](n\i) at (\i,0){};}
      \draw (n0)--(n1) node[lab]{$6$};
      \draw (n1)--(n2);
    } \\

  \end{tabular}

  \end{tabular}

  \caption{The irreducible spherical and affine Coxeter diagrams.}
  \label{fig:coxeter-diagrams}
\end{figure}

For any $I\subset S$ (or subdiagram $I\subset D$), we can consider the \emph{standard parabolic} subgroup $W_I\subset W$ generated by $I$. A \emph{parabolic subgroup} is one which is conjugate to a standard parabolic. A parabolic subgroup $wW_Iw^{-1}$ is a Coxeter group with Coxeter system $(wW_Iw^{-1}, wIw^{-1})$. We call a Coxeter group \emph{spherical} if it is finite and \emph{affine} if it is isomorphic to a direct product of the groups corresponding to the diagrams in the second column of figure \ref{fig:coxeter-diagrams}:

Let $L$ be an even lattice. Then, any vector $r\in L$ with $r^2=2$ (called a \emph{root}) gives rise to a reflection 
\[s_r(x)\coloneqq x-\langle r, x\rangle\cdot x.\] 
As $r$ ranges over the roots of $L$, these reflections generate a Coxeter group $W_L\subset O(L)$. A Coxeter diagram $D_L$ for $W_L$ can be obtained by choosing a set of positive simple roots in $L$. For such a group, we treat the vertices of $D$ as reflections $s_r\in W_D$ or as roots $r\in L$, depending on the context. For example, when $I\subset D$ is a subdiagram, we write $\langle I \rangle\subset L$ for the sublattice generated by the roots in $I$. When $L$ has signature $(n, 1)$, there are two types of infinite edges in $D$. While the order of $s_{r_1}s_{r_2}$ is infinite whenever $\langle r_1, r_2\rangle\leq -2$, we use a double line (as in the case of $\tilde{A}_1$ in figure \ref{fig:coxeter-diagrams}) when $\langle r_1, r_2\rangle=-2$ and a dotted line otherwise. Geometrically, in both cases the mirrors of $s_{r_1}, s_{r_2}$ are parallel. In the first case, they meet in a limit point in $\overbar{\HH}^n$, while in the second case, they diverge.

\subsection{Involutions in Coxeter groups}
\begin{figure}[htbp]
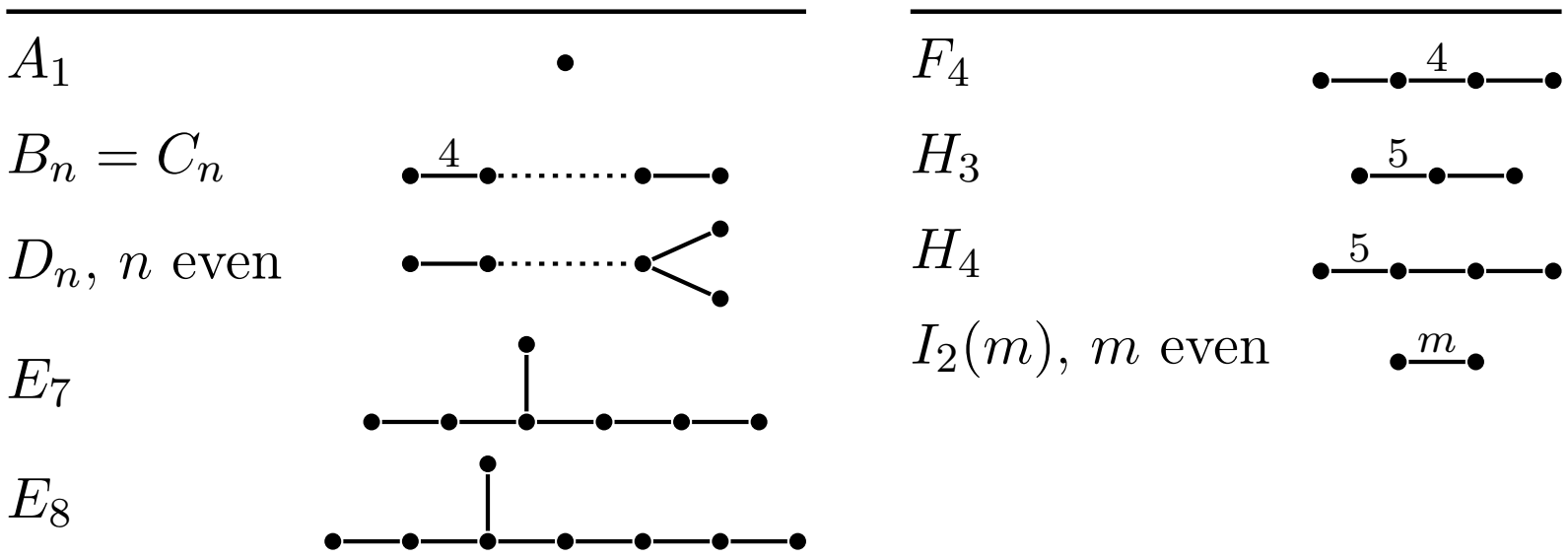

  \centering
  \setlength{\tabcolsep}{4pt}
  \begin{tabular}{@{}c@{\hspace{7mm}}c@{}}
 
  \begin{tabular}[t]{@{}l c@{}}
    \toprule
 
    $A_1$ & \cx{
      \node[cdot](a) at (0,0){};
    } \\[1.1ex]
 
    $B_n = C_n$ & \cx{
      \node[cdot](a) at (0,0){};
      \node[cdot](b) at (1,0){};
      \node[cdot](c) at (3,0){};
      \node[cdot](d) at (4,0){};
      \draw (a)--(b) node[lab]{$4$};
      \draw[cont] (b)--(c); \draw (c)--(d);
    } \\[1.1ex]
 
    $D_n$, $n$ even & \cx{
      \node[cdot](a) at (0,0){};
      \node[cdot](b) at (1,0){};
      \node[cdot](c) at (3,0){};
      \node[cdot](e) at (4,0.45){};
      \node[cdot](f) at (4,-0.45){};
      \draw (a)--(b); \draw[cont] (b)--(c);
      \draw (c)--(e); \draw (c)--(f);
    } \\[1.5ex]
 
    $E_7$ & \cx{
      \foreach \i in {0,...,5} {\node[cdot](n\i) at (\i,0){};}
      \node[cdot](t) at (2,1){};
      \draw (n0)--(n1)--(n2)--(n3)--(n4)--(n5);
      \draw (n2)--(t);
    } \\[1.5ex]
 
    $E_8$ & \cx{
      \foreach \i in {0,...,6} {\node[cdot](n\i) at (\i,0){};}
      \node[cdot](t) at (2,1){};
      \draw (n0)--(n1)--(n2)--(n3)--(n4)--(n5)--(n6);
      \draw (n2)--(t);
    } \\

  \end{tabular}
 
  &
 
  \begin{tabular}[t]{@{}l c@{}}
    \toprule
 
    $F_4$ & \cx{
      \foreach \i in {0,...,3} {\node[cdot](n\i) at (\i,0){};}
      \draw (n0)--(n1);
      \draw (n1)--(n2) node[lab]{$4$};
      \draw (n2)--(n3);
    } \\[1.1ex]
 
    $H_3$ & \cx{
      \foreach \i in {0,...,2} {\node[cdot](n\i) at (\i,0){};}
      \draw (n0)--(n1) node[lab]{$5$};
      \draw (n1)--(n2);
    } \\[1.1ex]
 
    $H_4$ & \cx{
      \foreach \i in {0,...,3} {\node[cdot](n\i) at (\i,0){};}
      \draw (n0)--(n1) node[lab]{$5$};
      \draw (n1)--(n2)--(n3);
    } \\[1.1ex]
 
    $I_2(m)$, $m$ even & \cx{
      \node[cdot](a) at (0,0){};
      \node[cdot](b) at (1,0){};
      \draw (a)--(b) node[lab]{$m$};
    } \\

  \end{tabular}
 
  \end{tabular}
 
  \caption{The irreducible Coxeter diagrams whose group has nontrivial center.}
  \label{fig:coxeter-centre}
\end{figure}

Following \cite{Reimann_2025}, we can classify conjugacy classes of involutions in $W_D$ as follows. A spherical Coxeter group is of \emph{inc-type} if it is irreducible with nontrivial center. Such a group must be isomorphic to one of the groups in figure \ref{fig:coxeter-centre}.

An \emph{inc-type coclique} is now a subdiagram $I\subset D$ whose connected components are all of inc-type. We say that two inc-type cocliques $I, J\subset D$ are \emph{odd-adjacent} if
\begin{enumerate}
    \item There is a subdiagram $K\subset D$ such that 
    \[I\cong K\sqcup A_1^n\cong J.\]
    \item The diagrams $I\setminus K$ and $J\setminus K$ differ by at most one vertex.
    \item There is an odd edge $e(s_I, s_J)$ in $D$ such that $s_I\in I\setminus I\cap J$ and $s_J\in J\setminus I\cap J$. 
\end{enumerate}
Now, let the \emph{$k$-odd graph} $D^{(k)}$ be the graph with one vertex for each rank $k$ inc-type coclique in $D$ and an edge $e(I, J)$ whenever $I, J$ are odd-adjacent. Clearly, every rank $k$ inc-type coclique $I$ gives rise to an involution $w_I$, by multiplying the central elements of its components. In fact, we have:
\begin{The}[\cite{Reimann_2025} Corollary $1.2$]
    There is a bijection between conjugacy classes of (nontrivial) involutions in $W_D$ and connected components of $\sqcup_kD^{(k)}$.
\end{The}

\section{Nonabelian cohomology and fixed components}
In the following section, let $\mathbb{X}^n$ denote either $\RR^n$ or $\HH^n$. If $G\subset \Isom(\X^n)$ is a discrete group of isometries, acting without fixed points on $\X^n$, then $\X^n/G$ is a smooth manifold of constant curvature. Next, if $\Theta\subset \Isom(\X^n)$ is another discrete subgroup normalizing $G$, then the action $\Theta\curvearrowright \X^n$ descends to an action on $\X^n/G$. While the set of fixed points $\Fix(\Theta\curvearrowright \X^n)$ is connected, the action on $\X^n/G$ may have many different connected components. The \emph{nonabelian cohomology sets} $H^1(\Theta, G)$ give a systematic way of parametrizing these components. Almost all the ideas here are contained in the article \cite{Rohlfs-Schwermer} of Rohlfs-Schwermer, while the definitions and basic statements are mostly from Serre's book \cite{Serre97}.
\subsection{Notation}
Let $\Theta$ be a group acting on a set $X$. Denote the set of fixed points by $X^\Theta$, and the action on elements by $s\cdot x={}^sx$. 
If $\Theta=\langle s\rangle$ is generated by a single element, we allow ourselves to omit the brackets.
Next, suppose $\Theta$ acts on a group $G$ by automorphisms. A \emph{cocycle} is a map 
$a:\Theta\to G$ (written $s\mapsto a_s$) satisfying 
\[a_{st}=a_s\cdot {}^sa_t\]
for all $s, t\in \Theta$. We denote the set of cocycles by $Z^1(\Theta, G)$. Note that this is naturally a pointed set, with base point given by the \emph{trivial cocycle} $1_G\equiv e_G$. 
Next, we say that two cocycles $a, b\in Z^1(\Theta, G)$ are \emph{equivalent}, if there is a $g\in G$ such that
\[b_s=g^{-1}\cdot a_s\cdot {}^sg.\]
Then, the \emph{first cohomology set} of $\Theta$ with coefficients in $G$ is defined as
\[H^1(\Theta, G)\coloneqq Z^1(\Theta, G)/\sim.\]

Next, assume $\Theta$ and $G$ both act on a set $X$ such that ${}^s(g\cdot x)={}^sg\cdot{}^sx$ for every $x\in X$, $s\in \Theta$ and $g\in G$. Then, given a cocycle $a\in Z^1(\Theta, G)$, we can define an \emph{$a$-twisted} $\Theta$-action $\Theta\curvearrowright^aX$ by 
\[s\cdot_a x\coloneqq a_s\cdot {}^sx.\]
The set of fixed points under the $a$-twisted operation is denoted by 
        \[X(a)\coloneqq \text{Fix}(\Theta\curvearrowright^a X).\]
        Note that different representatives of $[a]$ in $H^1(\Theta, G)$ give rise to different actions.
In this notation, $X^\Theta=X(1_G)$.\\

\subsection{The long exact sequence associated to a subgroup of $G$}
Let $H\subset G$ be a subgroup which is stable under the action of $\Theta$. There is a natural map
\[H^1(\Theta, H)\to H^1(\Theta, G)\]
which takes a cocycle $a\in Z^1(\Theta, H)$ to its equivalence class in $H^1(\Theta, G)$. In this section, we show that this map fits into a natural long exact sequence of pointed sets.
\begin{Def}
Let $(A, *_A), \space (B, *_B)$ and $(C, *_C)$ be pointed sets. A sequence of pointed maps
\[
\begin{tikzcd}
    A\arrow[r, "f"] & B \arrow[r, "g"] & C
\end{tikzcd}
\]
is called \emph{exact} at $B$ if \[g^{-1}(*_C)=f(A).\]
\end{Def}
Note that there is a forgetful functor taking a group $G$ to the pointed set $(G, e_G)$, and this functor preserves exact sequences.

Since $H$ is $\Theta$-stable, $\Theta$ acts on the set $G/H$, and there is a natural map 
\[\delta:(G/H)^\Theta\to H^1(\Theta, H)\]
obtained as follows: Take $gH\in (G/H)^\Theta$ and pick a preimage $g\in G$. Then, define the cocycle $\delta(gH)$ as
\[\delta(gH)_s\coloneqq g^{-1}\cdot {}^sg.\]
To see that this is well-defined, set $g'=gh$ for some $h\in H$. Then 
\[g'^{-1}\cdot {}^sg'=h^{-1}g^{-1}\cdot {}^sg\cdot {}^sh,\]
so the two cocycles give the same class in $H^1(\Theta, H)$.
We now have the following:
\begin{Prop}
    For any $\Theta$-stable subgroup $H\subset G$, the sequence
    \[
    \begin{tikzcd}
        1\arrow[r] & H^{\Theta} \arrow[r] & G^{\Theta}\arrow[r] & (G/H)^\Theta \arrow[r, "\delta"] & H^1(\Theta, H)\arrow[r] & H^1(\Theta, G)
    \end{tikzcd}
    \]
    is an exact sequence of pointed sets.
\end{Prop}
The situation improves in two ways when $H\subset G$ is a normal subgroup. First, in this case, $H^1(\Theta, G/H)$ is defined and there is a map 
\[H^1(\Theta, G)\to H^1(\Theta, G/H)\] given by postcomposing a cocycle with the quotient map $G\to G/H$. Secondly, $(G/H)^\Theta$ is now a group which acts on $H^1(\Theta, H)$. To see this action, take $gH\in G/H$, $a\in Z(\Theta, H)$, choose a preimage $g\in G$ and
define the cocycle $gH\circ a$ by
\[(gH\circ a)_s\coloneqq g^{-1}\cdot a_s\cdot {}^sg.\]
The following gives some properties of the map and the action.
\begin{Prop}
    \begin{enumerate}
        \item 
    If $H\subset G$ is a normal subgroup, the sequence 
    \[
    \begin{tikzcd}[column sep=1.9em]
        1\arrow[r] & H^{\Theta} \arrow[r] & G^{\Theta}\arrow[r] & (G/H)^\Theta \arrow[r, "\delta"] & H^1(\Theta, H)\arrow[r] & H^1(\Theta, G) \arrow[r] & H^1(\Theta, G/H)
    \end{tikzcd}
    \]
    is an exact sequence of pointed sets.
    \item Two elements in $H^1(\Theta, H)$ have the same image in $H^1(\Theta, G)$ if and only if they are in the same $(G/H)^\Theta$-orbit.
    \end{enumerate}
\end{Prop}
\subsection{From cocycles to fixed components and back again}
We now return to geometry. Let $\X^n$ denote either $\RR^n$ or $\HH^n$ and let $G, \Theta\subset \Isom(\X^n)$ be two discrete subgroups such that $G$ is torsion free and normalized by $\Theta$. Assume further that $\Theta$ is finite. We start with the following Lemma:
\begin{Lem}
  The fixed-point set $\Fix(\Theta\curvearrowright \X^n)$ is a connected, totally geodesic and nonempty submanifold of $\X^n$.
\end{Lem}
\begin{proof}
  We begin by showing connectedness. Assume $x, y\in \X^n$ are fixed by $\Theta$ and let $\gamma:[0, 1]\to \X^n$ be the unique geodesic connecting $x$ and $y$. Since $\Theta$ acts by isometries, it must map $\gamma$ to a geodesic $\gamma'$ connecting $x$ and $y$. By uniqueness, $\gamma=\gamma'$, so $\gamma\subset \X^n$.
  
  Next, the set of fixed points is totally geodesic by \cite{kobayashi}, Theorem $1.10.15$. Finally, since $\Theta$ is finite, \cite{helgason} Proposition I$.13.5$ ensures that it is nonempty.
\end{proof}

Now, let $\Theta$ act on $G$ by conjugation. Then, for $s\in \Theta$, $g\in G$ and $x\in \X^n$, we have 
\[{}^s(g\cdot x)=(s g)\cdot x=(sgs^{-1})\cdot (s\cdot x)={}^sg\cdot {}^sx,\]
so the actions are compatible. It follows that $\Theta$ also acts on the quotient $\X^n/G$. Furthermore, for any cocycle $a\in Z^1(\Theta, G)$, the $a$-twisted action $\Theta\curvearrowright^a\X^n$ also descends to an action $\Theta\curvearrowright^a\X^n$. This action coincides with the untwisted action since 
\[s\cdot_a[x]=[s\cdot_ax]=[a_s\cdot{}^sx]=[{}^sx]=s\cdot [x].\]  
Denote the quotient map by $\pi:\X^n\to \X^n/G$. For any cocycle $a\in Z^1(\Theta, G)$, the fixed-point set
\[X(a)\coloneqq \Fix(\Theta\curvearrowright^a \X^n)\]
maps onto a connected component of $\Fix(\Theta\curvearrowright^a \X^n/G)$ under $\pi$, giving a map 
\[Z^1(\Theta, G)\to \pi_0(\Fix(\Theta\curvearrowright\X^n/G)).\] In fact, if $a, b\in Z^1(\Theta, G)$ are equivalent cocycles, $X(a)$ and $X(b)$ both map to the same connected component under $\pi$, so we get a map 
\[H^1(\Theta, G)\to \pi_0(\Fix(\Theta\curvearrowright\X^n/G)).\]

To construct the inverse map, pick a point $[x]\in \Fix(\Theta\curvearrowright\X^n/G)$ with representative $x\in \X^n$. Then, for every $s\in \Theta$, there is a unique (since $G$ acts without fixed points) element $a_s\in G$ satisfying 
 \[{}^sx=a_s\cdot x.\]

 \begin{Lem}
  The map $s\mapsto a_s^{-1}$ defines a cocycle in $Z^1(\Theta, G)$. Furthermore, choosing a different representative $y$ of $[x]$ gives rise to an equivalent cocycle.
 \end{Lem}
 \begin{proof}
  For the first part, we have 
            \[(st)\cdot x={}^s (t\cdot x)={}^s(a_t\cdot x)={}^sa_t\cdot {}^sx=({}^sa_t\cdot a_s)\cdot x.\]
            For the second part, let $y=g\cdot x$ for some $g\in G$. Then 
            \[b_s\cdot y={}^sy={}^s(g\cdot x)={}^sg\cdot {}^sx=({}^sg\cdot a_s\cdot g^{-1})\cdot y,\]
            so we have
            \[b_s^{-1}=g\cdot a_s^{-1}\cdot {}^sg^{-1}.\]
 \end{proof}

Summarizing, we have the following:
\begin{Prop}\label{fixed components and cohomology}
  There is a bijection 
  \[H^1(\Theta, G)\longleftrightarrow \pi_0(\Fix(\Theta\curvearrowright\X^n/G)),\]
  sending a class $[a]\in H^1(\Theta, G)$ to $\pi(X(a))$.
\end{Prop}

\section{Boundary tori and Coxeter cycles}
Let $L$ be a lattice of signature $(n, 1)$ and denote the \emph{negative cone} by
\[C_L=\{v\in L_\RR: \langle v, v\rangle < 0\}.\]
Then the \emph{hyperboloid model} of hyperbolic space is the subset 
\[\HH^n=\{v\in C_L^+: \langle v, v\rangle=-1\}.\]
Let $\Orth^+(L)$ be the index 2 subgroup preserving a connected component $C_L^+\subset C_L$. Then $\Orth^+(L)$ acts on $\HH^n$ by isometries.

Finally, assume that the group
\[W=\langle s_r\in \Orth^+(L):r^2=2 \rangle\]
generated by reflections in the roots of $L$ has finite index in $\Orth(L)$. We call such a lattice \emph{$2$-reflective}. Let $S\subset W$ be a generating set corresponding to a choice of simple positive roots in $L$. Then $(W, S)$ is a Coxeter group and \[\Lambda\coloneqq \Orth^+(L)/W\]
is the automorphism group of the Coxeter diagram $D$ of $W$. We will often regard a vertex of $r\in D$ as both a root in $L$ and as a reflection, depending on the context. In this section, we construct totally geodesic submanifolds from the Coxeter diagram $D$.
\subsection{Coxeter cycles}
Each spherical parabolic subgroup $W_I\subset W_D$ of rank $k$ fixes a totally geodesic subspace 
\[H_I\coloneqq \text{Fix}(W_I\curvearrowright\HH^n)=\bigcap_{r\in I}H_r.\]
If $\Gamma\subset W$ is a neat subgroup of $\Orth^+(L)$, we call the image 
\[Y_I\coloneqq \pi(H_I)\]
of $H_I$ under the projection $\pi:\HH^n\to X_\Gamma$ a \emph{Coxeter cycle}.
We would like to associate cohomology classes to the $Y_I$, so we need the following
\begin{Prop}\label{Jaffee}
    The Coxeter cycles are smooth orientable submanifolds of $X_\Gamma$.
\end{Prop}

\begin{proof} For this, we start by noting that we can obtain $H_I$ as the set of fixed points of a single element $c_I\in W_I$, called a \emph{Coxeter element} of $W_I$, which is defined as the product of the generators of $W_I$, i.e. 
\[c_I\coloneqq s_{i_1}\cdots s_{i_k}, \text{ for } i_j\in I.\]
Clearly, $c_I$ fixes every element of $H_I$. Conversely, if $x\in \HH^n$ is fixed by $c_I$, then, by Lemma $1$ in section $3.16$ of \cite{Humphreys_1990}, it must be fixed by $W_I$, so $x\in H_I$.
The Coxeter cycle $Y_I$ is the image of the natural map 
\[i:H_I/\Gamma_I\to \HH^n/\Gamma,\] where 
\[\Gamma_I=\Gamma\cap \Stab_W(H_I).\]

Neatness of $\Gamma$ ensures that $H_I/\Gamma_I$ is smooth and orientable, so it remains to show that $Y_I$ has no self-intersections.
This follows from Lemma $2.1$ of \cite{Millson-betti}, which uses the following argument: If $Y_I$ had self-intersections, there would be an element $\gamma\in \Gamma$ such that $ H_I\cap \gamma H_I\neq \varnothing$. Given such a $\gamma$, consider the element
\[\sigma=\gamma^{-1} c_I^{-1}\gamma c_I.\]
Since $\Gamma$ is normal in $O^+(L)$, we have $\sigma\in \Gamma$. But for any $y\in H_I\cap \gamma H_I$, 
\[\sigma y=\gamma^{-1} c_I^{-1}\gamma c_I\cdot y= y,\]
so $\sigma$ must be the identity since $\Gamma$ acts without fixed points. Thus, $\gamma\in \Gamma_I$, so the map $i$ is an embedding.
\end{proof}
Thus, for a Coxeter cycle $Y_I\subset X_\Gamma$ of rank $k$, there is a well-defined fundamental class 
\[[Y_I]\in H^k(X_\Gamma;\ZZ).\] Of course, this class may well be zero. The following sections are devoted to finding criteria that ensure the nonvanishing of $[Y_I]$.

\subsection{Boundary tori and affine subdiagrams}

Let $Y_I\subset X_\Gamma$ be a Coxeter cycle associated to some spherical subdiagram $I\subset D$ of rank $k$. In this section, we consider the closure of $Y_I$ in the Borel-Serre compactification of $X_\Gamma$, which we now recall briefly. For every isotropic line $\ell\subset L$ with primitive generator $e\in \ell$, the induced quadratic form on $\ell^\perp/\ell$ has signature $(n-1, 0)$. The stabilizer $\Stab_{O^+(L)}(\ell)$ acts on $\ell^\perp/\ell$ and, if $\Gamma$ is neat,  \[\Gamma_\ell\coloneqq \Gamma\cap \Stab_{O^+(L)}(\ell),\]
is a full-rank lattice in $(\ell^\perp/\ell)_\RR$.
We define the \emph{boundary torus} associated to $\ell$ as 
\[T_\ell\coloneqq (\ell^\perp/\ell)_\RR/\Gamma_\ell.\]
The \emph{Borel-Serre compactification} of $X_\Gamma$ is then, at least set-theoretically, given as
\[\overbar{X_\Gamma}\coloneqq X_\Gamma\cup \bigsqcup_{\ell}T_\ell,\]
where $\ell$ ranges over the $\Gamma$-orbits of isotropic lines in $L$. For more details, we refer to the detailed exposition in section $2$ of \cite{Funke-Millson}.

In the Borel-Serre compactification, $\overbar{Y}_I\subset\overbar{X}_\Gamma$ defines a homological fundamental class $[\overbar{Y}_I]_\bullet\in H_{n-k}(\overbar{X}_\Gamma, \partial \overbar{X}_\Gamma;\ZZ)$, whose Poincare dual can be identified with $[Y_I]\in H^{k}(X_\Gamma, \QQ)$ by using the homotopy equivalence $\overbar{X_\Gamma}\cong X_\Gamma$. To show that $[\overbar{Y}_I]_\bullet$ is nonzero, we can now consider the boundary map 
\[H_{n-k}(\overbar{X}_\Gamma, \partial \overbar{X}_\Gamma;\ZZ)\xrightarrow{\partial} H_{n-k-1}( \partial \overbar{X}_\Gamma;\ZZ)\cong \bigoplus_{\ell}H_{n-k-1}(T_\ell;\ZZ).\]
This map satisfies \[\partial[Y_I]_\bullet=[\partial Y_I]_\bullet=\bigoplus_\ell [\partial Y_I\cap T_\ell],\]
so if we can show that the class of $[\partial Y_I\cap T_\ell]_\bullet$ is nontrivial in $H_{n-k-1}(T_\ell)$ for some boundary torus $T_\ell$, we know that $[Y_I]\in H^{k}(X_\Gamma;\ZZ)$ must be nonzero. 
The remainder of this section will be devoted to finding criteria to decide when $\partial Y_I\cap T_\ell$ is a \emph{connected} subtorus of $T_\ell$, since these will always define a nontrivial homology class.

This is summarized in the following:
\begin{Prop}
    Let $Y_I$ be a Coxeter cycle whose intersection with some boundary torus $T_\ell\subset \partial\overbar{X}_\Gamma$ is connected and nonempty. Then $[Y_I]\in H^{n-k}(X_\Gamma;\ZZ)$ is nonzero.
\end{Prop}
\begin{proof}
    Since $\partial Y_I\cap T_\ell$ is nonempty, there is a $\Gamma$-translate of $\ell$ (which, without loss of generality, we take to be $\ell$ itself) such that $I\subset \ell^\perp.$ Thus, $U_I=(I^\perp\cap\ell)/\ell$ is a $n-k-1$-dimensional rational subspace of $(\ell^\perp/\ell)_\RR$, so
    \[U_I/(\Gamma_\ell\cap U_I)=\partial Y_I\cap T_\ell\]
    is a connected subtorus of $T_\ell$. Since the fundamental class of a subtorus is always nontrivial, the statement follows.
\end{proof}

We now bring the Coxeter group $W_D\subset O^+(L)$ into the picture. The main tool is the following proposition, originally by Vinberg in \cite{Vinberg1975}. Since the original paper is quite hard to find, we use the statement given in \cite{Scattone} (proposition $2.2.10$.):
\begin{Prop}\label{isotropics and affines}
    Let $L$ be a $2$-reflective lattice of signature $(n, 1)$, $\mathcal{P}\subset \HH^n$ a fundamental polytope for the Coxeter group $W_D\subset O^+(L)$.
    Then, 
    \begin{enumerate}
        \item every isotropic line in $L$ is $W_D$-equivalent to the line corresponding to  some vertex at $\infty$ (or cusp) of $\mathcal{P}$ ;
        \item the vertices at $\infty$ of $\mathcal{P}$ correspond to the maximal affine subdiagrams of rank $n-1$ of $D$. More precisely, the sublattice $\langle \tilde{P}\rangle\subset L$ contains a unique isotropic line.
    \end{enumerate}
\end{Prop}
Now, pick a spherical standard parabolic subgroup $W_I\subset W_D$ (if $W_I$ is some parabolic subgroup of $W_D$, we can conjugate $W_I$ into a standard parabolic, so we can assume $I\subset D$ without loss of generality). If there is a maximal affine subdiagram $\tilde{P}\subset D$ such that $I\subset \tilde{P}$, then, denoting the unique isotropic line by $\ell$, we have $\langle I\rangle \subset \ell^\perp$
, so $\overbar{Y}_I$ intersects the torus 
\[T_{\tilde{P}}\coloneqq T_\ell\]
nontrivially. We can also say something about the lattice $\ell^\perp/\ell$ associated to $\tilde{P}$. Inside each connected component of $\tilde{P}$, there is a (not necessarily unique) maximal irreducible spherical subdiagram. The union of these diagrams is a spherical diagram $P\subset \tilde{P}$ of rank $n-1$ and $\ell^\perp/\ell$ contains the \emph{root lattice}\[L_P\coloneqq \langle P\rangle.\]
In fact, we will see that there is a split short exact sequence 
\[0\to L_P\to W_{\tilde{P}}\to W_P\to 1,\]
so we can write \[W_{\tilde{P}}=W_P\ltimes L_P.\]
We will now describe the relevant maps in lattice-theoretic terms. To describe the first map, we define the \emph{Eichler transformation} $E_{e, x}\in O^+(L)$ associated to an isotropic vector $e\in L$ and a $x\in e^\perp$ as 
\[E_{e, x}(y)\coloneqq y+\langle y, x\rangle e-\langle y, e\rangle x- \frac{1}{2}\langle x, x\rangle \langle y, e\rangle e.\]
We now collect some of the relevant properties of these transformations:
\begin{enumerate}
    \item For any $y\in e^\perp$, $E_{e, x}(y)=y-\langle x, y\rangle e$. In particular, $E_{e, x}(e)=e$ and ${E_{e, x}}|_{\ell^\perp}$ acts trivially on $\ell^\perp/\ell$.
    \item For $y, z\in e^\perp$, $E_{e, x+z}(y)=(E_{e, x}\circ{E_{e, z}})(y)$.
    \item If $r\in e^\perp$ is a $2$-root, then so is $r+e$ and $E_{e, r}=s_{r+e}s_r$.
\end{enumerate}
Thus, the map $L_P\to W_{\tilde{P}}$ is given by
\[r\mapsto E_{e, r},\]
which is an injective homomorphism to $W_{\tilde{P}}$ by properties $2$ and $3$ above. By property $3$, $s_{r+e}$ and $s_r$ are identified in the quotient, so $W_{\tilde{P}}/L_P$ is generated by reflections in the roots of $e^\perp/\langle e\rangle$, which is exactly $W_P$. 

Now, set $\Gamma_{\tilde{P}}\coloneqq \Gamma\cap W_{\tilde{P}}$. If $\Gamma$ is neat, the image of $\Gamma_{\tilde{P}}$ in $W_P$ is trivial, so $\Gamma_{\tilde{P}}\subset L_P$ is a full-rank sublattice. Specializing further, if $\Gamma=\Gamma[p]$ is a neat congruence subgroup for some odd prime $p$ not dividing $\disc(L)$, we have the following. Define the \emph{divisibility} of a vector $v\in L$ as 
\[\text{div}(v)=\gcd(\langle v, x\rangle: x\in L).\]
Then,
\begin{Prop}\label{prime assumptions}
    Let $p$ be a prime as above. Let $e\in L$ be a primitive isotropic vector of divisibility $d=\text{div}(e)$ and assume $p\nmid d$. Then 
    \[\Gamma_{\tilde{P}}[p]= pL_P.\]
\end{Prop}
\begin{proof}
    If $x\in pL_P$, write $x=pz$. Then 
    \[E_{e, x}(y)=y+p(\langle y, z\rangle e - \langle y, e \rangle z -\frac{p}{2}\langle z, z\rangle\langle y, e\rangle e),\]
    so $E_{e, x}\equiv \Id \pmod p$
    Conversely, choose any $x\in L_P\subset L$. Then $E_{e, x}\in \Gamma_{\tilde{P}}[p]$ if and only if $E_{e, x}(y)-y\equiv 0\pmod p$ for all $y\in L$. Thus, we must have 
    \[E_{e, x}(y)-y=\langle y, x\rangle e-\langle y, e\rangle x- \frac{1}{2}\langle x, x\rangle \langle y, e\rangle e\]
    which is contained in $p\cdot e^\perp$ by the assumption on $x$ after projecting down to $e^\perp/e$, implies 
    \[-\langle y,e\rangle x\in pL_P.\]
    But, $\text{div}(e)$ divides $\langle y, e\rangle$ by definition, and we can choose $y\in L$ such that $\langle y, e\rangle=d$. Since we assumed $p\nmid d$, $x$ must already be contained in $pL_P$.
\end{proof}
\section{The main results}
\subsection{The boundary of a Coxeter cycle}
As before, let $I\subset D$ be a spherical subdiagram contained in some maximal affine $\tilde{P}\subset D$. In this section, we want to study the intersection $\partial Y_I\cap T_{\tilde{P}}$. The next proposition reduces this to a question about nonabelian cohomology.

\begin{Prop}\label{intersection with boundary torus}
    There is a canonical bijection
    \[\pi_0(\partial Y_I\cap T_{\tilde{P}})\cong \ker(\alpha:H^1(W_I, \Gamma_{\tilde{P}})\to H^1(W_I, \Gamma)).\]
\end{Prop}
\begin{proof}
    By Proposition \ref{fixed components and cohomology}, we have a commutative square of pointed sets
    \[
    \begin{tikzcd}
    \pi_0(\Fix(W_I\curvearrowright T_{\tilde{P}}))\arrow[r] \arrow[d, "i"] & H^1(W_I, \Gamma_{\tilde{P}})\arrow[d, "\alpha"]\\
    \pi_0(\Fix(W_I\curvearrowright X_\Gamma))\arrow[r, "~"] & H^1(W_I, \Gamma),
    \end{tikzcd}
    \]
where the horizontal maps are isomorphisms. The statement now follows from the fact that 
\[\pi_0(\partial Y_I\cap T_{\tilde{P}})=i^{-1}(\overbar{Y}_I),
\]
which is mapped isomorphically onto the preimage of $1_\Gamma$ under $\alpha$.
\end{proof}

Next, we specialize to the case that $I\subset {\tilde{P}}$ is an inc-type coclique with associated involution $w_I$ and $\Gamma=\Gamma[p]\cap W$ is a neat congruence subgroup satisfying the assumptions of Proposition \ref{prime assumptions}. The involution $w_I$ acts trivially on $H_I$ and by $-\Id$ on $\langle I\rangle$, so we can use it in place of the Coxeter element in Proposition \ref{Jaffee}. The long exact sequence for the pair $\Gamma_{\tilde{P}}\subset W_{\tilde{P}}$ reads:
\[
\begin{tikzcd}
    1\arrow[r] &\Gamma_{\tilde{P}}^{w_I}\arrow{r} & W_{\tilde{P}}^{w_I}\arrow[r] & (W_{\tilde{P}}/\Gamma_{\tilde{P}})^{w_I}\arrow[r, "\delta"] & H^1(w_I, \Gamma_{\tilde{P}})\arrow[r, "\beta_{\tilde{P}}"] & H^1(w_I, W_{\tilde{P}})
\end{tikzcd}
\]
We will now analyze the terms in this exact sequence.
\subsubsection{The map $\delta$}
To describe $\delta$, we use the following lemma:
\begin{Lem}\label{delta is trivial}
In the situation described above, the sequence 
\[\begin{tikzcd}
    1\arrow[r] &\Gamma_{\tilde{P}}^{w_I}\arrow{r} & W_{\tilde{P}}^{w_I}\arrow[r] & (W_{\tilde{P}}/\Gamma_{\tilde{P}})^{w_I}\arrow[r] & 1
\end{tikzcd}\]
is exact.
\end{Lem}
\begin{proof}
    We begin by describing the individual terms. By Proposition \ref{prime assumptions}, $\Gamma_{\tilde{P}}\cong pL_P$, so, using the splitting $W_{\tilde{P}}\cong W_P\ltimes L_P$, we have
    \[W_{\tilde{P}}/\Gamma_{\tilde{P}}\cong W_P\ltimes (L_P/pL_P).\]
    Next, since $w_I\in W_P$, 
    \[(w_I, 0)^{-1}\cdot (w, t)\cdot(w_I, 0)=(w_I^{-1}\cdot w\cdot w_I, w_I\cdot t),\]
    so we can describe the subgroups groups fixed by $w_I$ as
    \[W_{\tilde{P}}^{w_I}\cong W_P^{w_I}\ltimes L_P^{w_I} \text{ and } (W_{\tilde{P}}/\Gamma_{\tilde{P}})^{w_I}\cong W_P^{w_I}\ltimes (L_P/pL_P)^{w_I}.\]
    Thus, the exactness reduces to the surjectivity of $L_P^{w_I}\to (L_P/pL_P)^{w_I}$. For this, consider the sublattice $L_P^+\oplus L_P^-\subset L_P$ where $L_P^\pm$ are the $\pm1$-eigenspaces for $w_I$. Then $[L_P:L_P^+\oplus L_P^-]=2^k$ for some $k\geq 0$, since, for any $x\in L_P$, we can write
    \[2x=(1+w_I)x+(1-w_I)x\in L^+_P\oplus L_P^-.\]
    Thus, $2L_P\subset L^+_P\oplus L_P^-$, so $L_P^+\oplus L_P^-\to L_P/pL_P$ is surjective, which implies that $L_P^+\to (L_P/pL_P)^+$ must also be surjective.
\end{proof}

This shows that $\delta$ is the constant map, so, by exactness, \[\beta_{\tilde{P}}:H^1(w_I, \Gamma_{\tilde{P}})\to H^1(w_I, W_{\tilde{P}})\]
is injective. 

\subsubsection{The set $H^1(w_I, W_D)$}
We start by giving a general description of the set $H^1(\sigma, G)$, where $\sigma\in G$ is an element of order two acting on $G$ by conjugation.

\begin{Lem}
  There is a canonical bijection between $H^1(\sigma, G)$ and the set $cc_2(G)$ of conjugacy classes of involutions in $G$, which maps $1_G$ to the conjugacy class of $\sigma$.
\end{Lem}
\begin{proof}
  Let $a\in Z^1(\sigma, G)$ be a cocycle. Then, 
  \[e=a_{\sigma^2}=a_\sigma\cdot{}^\sigma a_\sigma=(a_\sigma\cdot \sigma)^2,\]
so $a$ gives rise to the involution $a_\sigma\cdot \sigma\in G$. If $b$ is another cocycle equivalent to $a$, then $b_\sigma=g^{-1}\cdot a_\sigma\cdot {}^\sigma g$ for some $g\in G$, so
\[b_\sigma\cdot \sigma=g^{-1}\cdot a_\sigma \cdot{}^\sigma g\cdot \sigma
=g^{-1}(a_\sigma\cdot \sigma)g,\]
so the map $a\mapsto a_\sigma\cdot\sigma$ gives rise to a well-defined map 
\[H^1(\sigma, G)\to cc_2(G).\]
Finally, an inverse map is given by mapping an involution $\mu\in cc_2(G)$ to the cocycle $a(\mu)\in Z^1(\sigma, G)$ defined by  \[a(\mu)_\sigma\coloneqq\mu\cdot \sigma.\]
Repeating the above calculation, one sees that conjugate involutions give equivalent cocycles, so we get a well-defined inverse map from $cc_2(G)$ to $H^1(\sigma, G)$.
\end{proof}
Now, let $W_D$ be an arbitrary finitely generated Coxeter group, and $I\subset D$ an inc-type coclique with associated involution $w_I$. Combining the above lemma with the results of section $2.3$, we get a bijection 
\[H^1(w_I, W_D)\longleftrightarrow \bigsqcup_k \pi_0(D^{(k)}),\]
where $D^{(k)}$ denotes the $k$-odd graph defined in section $2.3$. The image of $1_{W_D}$ under this bijection is the connected component $D_I^{(k)}\subset D^{(k)}$ which contains $I$.

\subsection{The intersection with a single cusp}

Consider the following commutative square induced by the map of pairs $(\Gamma_{\tilde{P}}, W_{\tilde{P}})\hookrightarrow(\Gamma, W_D)$:
\[
\begin{tikzcd}
    H^1(w_I, \Gamma_{\tilde{P}})\arrow[r, "\beta_{\tilde{P}}"] \arrow[d, "\alpha"] & H^1(w_I, W_{\tilde{P}})\arrow[d, "i"]  \\
    H^1(w_I, \Gamma)\arrow[r, "\beta_D"]  & H^1(w_I, W_D).
\end{tikzcd}
\]
If $a\in \ker(\alpha)$, then \[1_{W_D}=\beta_D\circ\alpha(a)=i(\beta_{\tilde{P}}(a)),\]
so, since $\beta_{\tilde{P}}$ is injective, $i$ must map the conjugacy class of the involution $\beta_{\tilde{P}}(a)w_I\in W_{\tilde{P}}$ to the conjugacy class of $w_I$ in $W_D$. In other words, the involutions $w_I$ and $\beta_{\tilde{P}}(a)w_I$ must be conjugate in $W_D$.

We can rephrase this in terms of the $k$-odd graphs ${\tilde{P}}^{(k)}$ and $D^{(k)}$. The involution $\beta_{\tilde{P}}(a)w_I\in W_{\tilde{P}}$ determines a connected component of ${\tilde{P}}^{(k)}$ which is contained in the component $D_I^{(k)}$ of $D^{(k)}$ containing $I$. If $a\in \ker(\alpha)$ is nontrivial, $D_I^{(k)}$ must contain at least two disjoint connected components of ${\tilde{P}}^{(k)}$, namely ${\tilde{P}}_I^{(k)}$ and the component determined by $a$. Thus, we get the following sufficient condition for $\partial Y_I\cap T_{\tilde{P}}$ to be connected:

\begin{Prop}\label{one component}
    Let $I\subset {\tilde{P}}$ be an inc-type coclique of rank $k$. If $D_I^{(k)}$ contains exactly one connected component of ${\tilde{P}}^{(k)}$, then $\ker(\alpha)=\{1_{\Gamma_{\tilde{P}}}\}$. 
\end{Prop}

We call an inc-type coclique $I\subset {\tilde{P}}$ satisfying this condition \emph{isolated}.
\begin{Cor}\label{isolated nonvanishing}
    Let $I\subset {\tilde{P}}$ be isolated of rank $k$. Then the class $[Y_I]\in H^k(X_\Gamma;\ZZ)$ is nonzero.
\end{Cor}
In fact, we can do a lot better. 
Consider the subset of $\tilde{P}^{(k)}$ defined by
    \[\mathcal{I}_P^k(\tilde{P}, D)\coloneqq \{J\in \tilde{P}_I^{(k)}: \tilde{P}_I^{(k)}\text{ isolated, } J\subset P\}.\]
    Our first main Theorem tells us the classes arising from these subdiagrams are linearly independent.
    Note that the restriction to subsets of $P$ is necessary, since the roots in $\tilde{P}$ are linearly independent.
\begin{The}\label{lower bound}
    For every inc-type coclique $I\in \mathcal{I}_P^k(\tilde{P}, D)$, the class $[Y_I]\in H^k(X_\Gamma;\QQ)$ is nonzero and the image of composition 
    \[\pi_{\tilde{P}}^k\circ \partial_{n-k}:\left \langle[Y_I]_*\in H_{n-k}(X_\Gamma;\QQ):I\in \mathcal{I}_P^k(\tilde{P}, D)\right \rangle \longrightarrow H_{n-k-1}(T_{\tilde{P}};\QQ)\]
    has dimension $\geq |\mathcal{I}_P^k(\tilde{P}, D)|$.
\end{The}

\begin{proof}
  Let $P=\{r_1, \dots, r_n\}\subset D$, where we regard the $r_i$ as roots in $L$, and set $V_P\coloneqq(L_P)_\QQ$. Then, $H_k(T_{\tilde{P}};\QQ)\cong \bigwedge^kV_P$ with basis $(r_I)_{I\subset P}$, where we use the notation 
  \[r_I\coloneqq r_{i_1}\wedge \dots \wedge r_{i_k}, \text{  } i_j\in I.\]
  Now, if $I\subset \tilde{P}$ is isolated, 
  write \[T_I=\partial Y_I\cap T_{\tilde{P}}.\]  The class $[T_I]\in H_{n-k}(T_{\tilde{P}};\QQ)$ can be described as follows: Choose a basis $x_1,\dots, x_{n-k}$ of $\langle I\rangle^\perp\subset V_P$. Then, under the identification above, 
  \[[T_I]=\lambda (x_1\wedge\dots \wedge x_{n-k})\]
for some $\lambda\in \QQ^*$. To show linear independence of these classes, let $\{r^1,\dots, r^n\}$ be the dual basis of $P$, defined by $\langle r_i, r^j\rangle=\delta_{ij}$. Then $\{r^j:j\in P\setminus I\}$ gives a basis of $\langle I\rangle^\perp$. Clearly, the elements $r^{j_1}\wedge\dots r^{j_{n-k}}$ obtained this way are linearly independent, since the $r^j$ for a basis of $V_P$.
\end{proof}

A helpful simplification occurs when $\tilde{P}=\tilde{A}_n$. In this case, the only inc-type cocliques are of type $A_1^k$ and the $k$-odd diagram $\tilde{A}_n^{(k)}$ is connected whenever $k\leq \frac{n}{2}$ by proposition $5.5$ in \cite{Reimann_2025}. Thus, we have
\begin{Lem}
    If $I\subset \tilde{A}_n\subset D$ is an inc-type coclique of rank $k\leq \frac{n}{2}$, then $I\subset \tilde{A}_n$ is isolated.
\end{Lem}

As a final note, we mention that there may be non-isolated diagrams that still only intersect $T_{\tilde{P}}$ in a single component. There are two things that can happen:  If $I\subset \tilde{P}$ is not isolated, there is a $J\subset \tilde{P}^{(k)}$ such that $w_I$ and $w_J$ are conjugate in $W_D$, so $w_J\in \ker(i:H^1(w_I, W_{\tilde{P}})\to H^1(w_I, W_D))$. But, $w_J$ need not lie in the image of $\beta_{\tilde{P}}$ and even if it does, if $a$ is the class in $H^1(w_I, \Gamma_{\tilde{P}})$ mapping to $w_J$, it might happen that $\alpha(a)$ is a nontrivial element in the kernel of $\beta_D$. These cases start to depend more on the arithmetic properties of $\Gamma$ and the lattice $L$, and we will not deal with them here.

\subsection{Translating the cycles}

We now use Theorem \ref{lower bound} to derive a lower bound for the dimension of the image of 
\[\partial:H_*(\overbar{X_\Gamma}, \partial \overbar{X_\Gamma})\to H_{*-1}(\partial\overbar{X_\Gamma}).\]

Recall from Proposition \ref{isotropics and affines} that the cusps of $X_\Gamma$ are in bijection with $\Gamma$-orbits of isotropic subspaces of $L$.  Under the action of $W_D$ on $X_\Gamma$, each cusp is a translate of one of the \emph{fundamental cusps} corresponding to maximal affine subdiagrams $\tilde{P}\subset D$. We say that a boundary torus $T\subset \partial\overbar{X_\Gamma}$ is of \emph{type} $\tilde{P}$, if $T$ is a $W_D$-translate of the boundary torus $T_{\tilde{P}}$.

Next, let $Y_I$ be a Coxeter cycle. Each connected component $T_I\subset\partial Y_I$ (called a \emph{cusp} of $Y_I$) is contained in a unique boundary torus $T$ of $X_\Gamma$. We define the \emph{type} of $T_I$ to be the type of $T$. 

Now, we can consider the subspace of $H_{n-k}(\overbar{X_\Gamma}, \partial\overbar{X_\Gamma})$ spanned by $W_D$-translates of $Y_I$. The following Proposition gives a lower bound for the dimension of this space.
\begin{Prop}
  Let $I\subset \tilde{P}$ be an isolated inc-type coclique and let $c_X$, $c_I$ denote the number of $\tilde{P}$-type cusps contained in $X_\Gamma$ and $Y_I$ respectively. Then
  \[\dim(\langle w\cdot Y_I: w\in W_D\rangle)\geq \left\lceil\frac{c_X}{c_Y}\right \rceil\]
\end{Prop}
\begin{proof}
   We proceed inductively as follows: Each Coxeter cycle $w\cdot Y_I$ contains at most $c_Y$ cusps of type $\tilde{P}$. So, if $c_I\leq c_X$, we may choose a cusp $c$ of type $\tilde{P}$ not contained in $Y_I$. If $w_2\in W_D$ sends $T_{\tilde{P}}$ to $T_c$, $Y_I$ and $w_2\cdot Y_I$ must give rise to linearly independent fundamental classes. Continuing on in this way, we can choose elements $e=w_1, \dots w_k$ such that the cycles $[w_i\cdot Y_I]_*$ are linearly independent as long as $k\cdot c_I\leq c_X$. Clearly, at the end of this process, we have produced $\frac{c_X}{c_I}$ linearly independent classes. 
\end{proof}
Luckily, both terms in this fraction can be computed quite easily. Starting with $c_X$, we can use the orbit-stabilizer formula to get
\[c_X= \frac{|W_D/\Gamma|}{|W_{\tilde{P}}/\Gamma_{\tilde{P}}|}. \]
\begin{Lem}\label{surjective reflection part}
  If $L$ is an indefinite $2$-reflective lattice and $p\nmid\disc(L)$ is an odd prime, $W_D/(\Gamma[p]\cap W_D)$ is an index $2$ subgroup of $O(L/pL)$.
\end{Lem}
\begin{proof}
  We will need some general facts about orthogonal groups, for which we refer to the book \cite{cassels1978rational}.
  Write $\Theta(L)\subset SO(L)$ for the kernel of the $\QQ$-spinor norm restricted to $SO(L)$ and $\Theta(L/pL)\subset SO(L/pL)$ for the kernel of the $\FF_p$-spinor norm.
  Since $L$ is indefinite, the strong approximation theorem for $\Theta(L)$ (see \cite{cassels1978rational}, Ch.$10$, Theorem $7.2$) tells us that the quotient map 
  \[q_p:\Theta(L)\to \Theta(L/pL)\]
  is surjective. Thus, the image of $O(L)$ under $q_p$ contains $\Theta(L/pL)$, so $q_p(W_D)\cap \Theta(L/pL)$ is a normal subgroup of $\Theta(L/pL)$. Now, it is a classical fact 
  that the central quotient $\Theta(L/pL)/Z(\Theta(L/pL))$ is simple, so $q_p(W_D)\cap \Theta(L/pL)$ is either equal to $\Theta(L/pL)$ or contained in its center. 
  
  Let $s_{r_1}, s_{r_2}\in D$ be two reflections in $W_D$ such that $s_{r_1}s_{r_2}$ has order $\geq 3$. Then $q_p(W_D)\cap \Theta(L/pL)$ contains the noncentral element $q_p(s_{r_1}s_{r_2})$, so we must be in the first case. 

Now, the image of a reflection $s_r\in W_D$ under $q_p$ has determinant $-1$, so the index $[W_D:\Theta(L/pL)]$ is at least $2$. On the other hand, we have
  \[q_p(W_D)\subset
  \begin{cases}
    \ker(\text{sp}_{\FF_p}), &\text{ if $2$ is a nonsquare mod $p$} \\
    \ker(\det\cdot \text{ sp}_{\FF_p}), &\text{ if $2$ is a square mod $p$.}
  \end{cases}
  \]
  where $\text{sp}_{\FF_p}$ is the spinor norm, so $[O(L/pL):q_p(W_D))]\geq 2$. putting everything together, we see that $[O(L/pL):q_p(W_D)]=2$.
\end{proof}

Combining this with Proposition \ref{prime assumptions}, we see that 
\[c_X= \frac{|W_D/\Gamma|}{|W_{\tilde{P}}/\Gamma_{\tilde{P}}|}
= \frac{|O(L/pL)|}{2\cdot p^{n-1}\cdot|W_{P}|}.\]

Next, we want to compute $c_Y$. By the main theorem of \cite{Brink1999}, the normalizer of $W_I$ in $W_D$ splits as a semidirect product
\[N_{W_D}(W_I)=W_I\rtimes(W_{I^\perp}\rtimes \Lambda_I),\]
where $W_{I^\perp}$ is the \emph{reflection part}, generated by reflections in the roots in $\langle I\rangle^\perp$, and $\Lambda_I$ is the \emph{nonreflection part}, which acts on $W_{I^\perp}$ by permuting the roots in $\langle I\rangle^\perp$. By abuse of notation, we will denote the (possibly infinite) Coxeter diagram of $W_{I^\perp}$ by $I^\perp$.

Write 
\[L_I=\langle I^\perp\rangle\subset L\]
for the lattice spanned by the roots in $I^\perp$
and set \[\Gamma_I\coloneqq\Gamma\cap N_{W_D}(W_I).\]
For any maximal affine subdiagram $\tilde{Q}$ 
of the Coxeter diagram $I^\perp$ of $W_{I^\perp}$, the group $W_{\tilde{Q}}$ must be contained in some maximal affine subgroup $H$ of $W_D$. If the cusp in $Y_I$ associated to $\tilde{Q}$ is of type $\tilde{P}$, $H$ is conjugate to $W_{\tilde{P}}$. We say that the diagram $\tilde{Q}\subset I^\perp$ is of \emph{$\tilde{P}$-type}. Note that there may be multiple $\tilde{P}$-type subdiagrams in $I^\perp$.

From now on, we assume that the group $\Lambda_I$ is finite. Then $W_{I^\perp}\subset O(L_I)$ has finite index and Lemma \ref{surjective reflection part} shows that 
\[|W_{I^\perp}|=\frac{1}{2}\cdot|O(L_I/pL_I)|.\] 
On the other hand, Proposition \ref{prime assumptions} implies that the stabilizer of the cusp associated to $\tilde{Q}$  has order
\[|W_{\tilde{Q}}/\Gamma_I|=p^{n-k-1}\cdot |W_Q|.\]

Thus, we have 
\[c_Y=\frac{|O(L_I/pL_I)|}{2\cdot p^{n-k-1}} \sum_{\tilde{Q}\subset I^\perp}\frac{1}{|W_Q|},\]
where $\tilde{Q}$ ranges over all $\tilde{P}$-type subdiagrams if $I^\perp$.
Putting these two expressions together, we get our second main Theorem:
\begin{The}\label{Main theorem 2}
    Let $\Gamma=\Gamma[p]\cap W_D$ for some prime $p\geq 3$, and let $I\subset \tilde{P}$ be an inc-type coclique in a maximal affine subdiagram $\tilde{P}$ of $D$. Assume that the nonreflection part $\Lambda_I$ of $N_{W_D}(W_I)$ is finite.
     Then
    \[\dim\left( \left\langle [w\cdot Y_I]: w\in W_D\right\rangle\right)\geq \left \lceil\frac{1}{p^k}\cdot
    \frac{|O^{\varepsilon_X}(n+1,\FF_p)|}{|O^{\varepsilon_Y}(n-k+1, \FF_p)|}\cdot \frac{1}{|W_P|\cdot \sum_{\tilde{Q}}\frac{1}{|W_Q|}}\right\rceil,\]
    where \[\varepsilon_X=\left (\frac{-1^{\frac{n+1}{2}}\cdot\disc(L)}{p}\right ) \space\text{ and } \space\varepsilon_Y=\left (\frac{-1^{\frac{n+1-k}{2}}\cdot\disc(I^\perp)}{p}\right )\] whenever $n+1$ or $n-k+1$ are even, and $\tilde{Q}$ ranges over all $\tilde{P}$-type subdiagrams of $I^\perp$.
\end{The}

\section{Examples}
In this section, we apply our results to some concrete lattices. Here, $A_n, D_n, E_n$ refer to both the root lattices and the Coxeter diagrams of the respective type, depending on the context. We denote the two-dimensional lattice with Gram matrix $ \begin{psmallmatrix}0 & 1\\ 1 & 0\end{psmallmatrix}$ by $H$ and refer to it as the \emph{hyperbolic plane}.

\subsection{Warming up}
\begin{figure}[htbp]
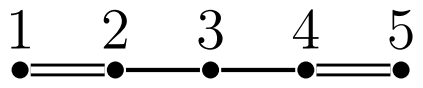

  \centering
  \begin{tabular}{@{}c@{\hspace{7mm}}c@{\hspace{3mm}}c@{}}
  \cxd[4.2mm]{%
    \path[use as bounding box] (-0.200,-0.200) rectangle (10.200,1.200);

    \node[cdot](u6) at (4.000,0.000){};
    \node[cdot](u7) at (5.500,0.000){};
    \node[cdot](u8) at (7.000,0.000){};
    \node[cdot](u9) at (8.500,0.000){};
    \node[cdot](u12) at (10.000,0.000){};
   
    \node[above] at (4,0) {1};
    \node[above] at (5.5,0) {2};
    \node[above] at (7,0) {3};
    \node[above] at (8.5,0) {4};
    \node[above] at (10,0) {5};

    \draw[par, bridge] (u6)--(u7);
    \draw (u7)--(u8);
    \draw (u8)--(u9);
    \draw[par, bridge] (u9)--(u12);
  }
  \end{tabular}
  \caption{The Coxeter diagram of the reflection group of $ A_1^2\oplus H$.}
  \label{A_1^2H}
\end{figure}

We start with a simple case to illustrate our results.
The lattice $L=A_1^2\oplus H$ has discriminant $-4$ and is $2$-reflective with Coxeter diagram pictured in figure \ref{A_1^2H}. Thus, the subgroup $\Gamma=\Gamma[p]\cap W_D$ is neat whenever $p\geq 3$.

There is a unique maximal affine subdiagram $\tilde{P}=\{1, 2, 3, 4\}$ of combinatorial type $\tilde{A_1}^2$. We start by applying Corollary \ref{isolated nonvanishing} to the inc-type coclique $I=\{1\}$. The $1$-odd graph $\tilde{P}^{(1)}$ consists of $4$ disconnected vertices, while $D^{(1)}=\{\{1\}, \{2, 3, 4\}, \{5\}\}$. It follows that the components $\{1\}$ and $\{5\}$ of $\tilde{P}^{(1)}$ are isolated, while the components $\{2\}$ and $\{4\}$ are not. Thus, the classes $[Y_{\{1\}}]$ and $[Y_{\{5\}}]$ are nonzero in $H^1(X_\Gamma;\QQ)$. 

Next, we want to apply Theorem \ref{Main theorem 2} to $I=\{1\}$.
The group $W_{I^\perp}$ is generated by the reflections $s_3, s_4$ and $s_5$, so $W_{I^\perp}$ is isomorphic to the \emph{triangle group } $T(2, 3, \infty)$ and $L_I=A_1\oplus H$. The maximal affine subdiagram $\tilde{Q}=\{4, 5\}\subset I^\perp$ is the unique $\tilde{P}$-type subdiagram of $I^\perp$, so Theorem \ref{Main theorem 2} gives the lower bound 
\[b_1(X_\Gamma)\geq 
\dim(\langle [w\cdot Y_I]: w\in W_D\rangle)
\geq
\left\lceil
\frac{1}{p}
\cdot\frac{|O^{\varepsilon_X}(4, \FF_p)|}{|O(3, \FF_p)|}
\cdot \frac{W_{Q}}{W_{P}}
\right\rceil
=
\frac{1}{2}
\cdot\left (p-\left (\frac{-1}{p}\right ) \right ). \] 
We now turn to more complicated examples.
\subsection{The lattice $H\oplus E_8$}
Our first real example is the lattice $II_{9, 1}=H\oplus E_8$, the unique even unimodular lattice of signature $(9, 1)$. Conway-Sloane show (\cite{Conway-Sloane}, Theorem $27.2.1$) that this lattice is reflective with the following Coxeter diagram:

\begin{figure}[htbp]
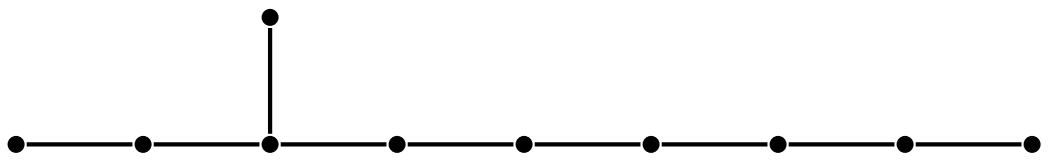

  \centering
  \begin{tabular}{@{}c@{\hspace{7mm}}c@{\hspace{3mm}}c@{}}
  \cxd[4.2mm]{%
    \path[use as bounding box] (-0.200,-0.200) rectangle (10.200,1.200);
    \node[cdot](u1) at (0.000,0.000){};
    \node[cdot](u2) at (4.000,2.000){};
    \node[cdot](u3) at (2.000,0.000){};
    \node[cdot](u4) at (4.000,0.000){};
    \node[cdot](u5) at (6.000,0.000){};
    \node[cdot](u6) at (8.000,0.000){};
    \node[cdot](u7) at (10.000,0.000){};
    \node[cdot](u8) at (12.000,0.000){};
    \node[cdot](u9) at (14.000,0.000){};
    \node[cdot](u12) at (16.000,0.000){};
    \draw (u1)--(u3);
    \draw (u2)--(u4);
    \draw (u3)--(u4);
    \draw (u4)--(u5);
    \draw (u5)--(u6);
    \draw (u6)--(u7);
    \draw (u7)--(u8);
    \draw (u8)--(u9);
    \draw (u9)--(u12);
  }
  \end{tabular}
  \caption{The Coxeter diagram of the reflection group of
    $ H\oplus E_8$.}
  \label{HE8}
\end{figure}

Thus, there is a unique $W_D$-orbit of isotropic lines in $L$, corresponding to the unique $\tilde{E}_8$ subdiagram of $D$. 

Again, we start by applying Theorem \ref{lower bound}. By computing the $k$-odd graphs $\tilde{P}=\tilde{E}_8^{(k)}$ and $D^{(k)}$, we obtain the table \ref{table HE8}, which lists the order of $\mathcal{I}_{E_8}^k(\tilde{E}_8, D)$ for all values of $k$. 

\begin{figure}
  \centering
\begin{tabular}{||c | c | c | c ||}
\hline
& & & \\[-2ex]
 $k$ & $|\mathcal{I}_{E_8}^k(\tilde{E}_8, D)|$ &  $k$ & $|\mathcal{I}_{E_8}^k(\tilde{E}_8, D)|$ \\ 
 \hline \hline 
 1 & 8  & 5 & 2\\ 
 \hline
 2 & 21 & 6 & 1 \\
 \hline
 3 & 21 & 7 & 1\\
 \hline
 4 & 1 & 8 & 1\\  
 \hline
\end{tabular}
\caption{The lower bounds obtained by applying Theorem \ref{lower bound} to the cusps associated to the maximal affine subdiagram $\tilde{E}_8\subset D$ for the lattice $L=H\oplus E_8$. }
\label{table HE8}
\end{figure}

Next, since these values are all nonzero, we can choose an inc-type coclique $I\subset E_8$ in every rank such that $[Y_I]$ is nonzero. For a choice of isolated subdiagrams $\{I_k\}_k$ where $I_k\in \mathcal{I}_{E_8}^k(\tilde{E}_8, D)$, we list the Coxeter diagrams of $W_{I^\perp}$ together with the values of $\frac{c_X}{c_Y}$ in figure $6$.

\begin{figure}
  \centering
  \providecommand{\toprule}{\hline}%
  \providecommand{\midrule}{\hline}%
  \providecommand{\bottomrule}{\hline}%
  \tikzset{
    coxpic/.style={
      x=5.2mm, y=5.2mm, thick,
      baseline={([yshift=-.6ex]current bounding box.center)},
      cdot/.style={circle, fill=black, inner sep=0pt, minimum size=3.6pt},
      par/.style={double distance=1.3pt, line width=0.55pt},
      num/.style={font=\tiny, inner sep=1.5pt}}}%
  \label{tab:coxeter-HE8}
  \medskip
  \begin{tabular}{@{}l  c  l@{}}
    \toprule
    $I$ & $W_{I^\perp}$ & $\frac{c_X}{c_{Y_I}}$ \\
    \midrule
    \noalign{\vskip 0.6ex}
 
    $A_1$ &
    \begin{tikzpicture}[coxpic]
      \foreach \i/\k in {0/8, 1/1, 2/2, 3/3, 4/4, 5/5, 6/6, 7/7} {
        \node[cdot](r\k) at (\i,0){};
        \node[num, below] at (r\k) {};
      }
      \node[cdot](r9) at (3,1){};
      \node[num, right] at (r9) {};
      \draw (r8)--(r1)--(r2)--(r3)--(r4)--(r5)--(r6)--(r7);
      \draw (r3)--(r9);
    \end{tikzpicture}
    & $\frac{|W_{E_7}|}{|W_{E_8}|} p^3(p^5-1)$ \\ \noalign{\vskip 1.8ex}
 
    $A_1^2$ &
    \begin{tikzpicture}[coxpic]
      \node[cdot](a) at (0,0.45){};
      \node[cdot](b) at (0,-0.45){};
      \foreach \i in {1,...,5} {\node[cdot](n\i) at (\i,0){};}
      \node[cdot](t) at (3,1){};
      \draw (a)--(n1); \draw (b)--(n1);
      \draw (n1)--(n2)--(n3)--(n4)--(n5);
      \draw (n3)--(t);
    \end{tikzpicture}
    & $\frac{|W_{D_6}|}{|W_{E_8}|} p^6(p^5-1)(p^4+\left(\frac{-1}{p}\right)) $ \\ \noalign{\vskip 1.8ex}
 
    $A_1^3$ &
    \begin{tikzpicture}[coxpic]
      \foreach \i in {0,...,5} {\node[cdot](n\i) at (\i,0){};}
      \node[cdot](u) at (1,0.9){};
      \node[cdot](d) at (1,-0.9){};
      \draw (n0)--(n1)--(n2)--(n3)--(n4);
      \draw (u)--(n1)--(d);
      \draw[par] (n4)--(n5);
    \end{tikzpicture}
    & $\frac{2|W_{D_4}|}{|W_{E_8}|} p^8(p^5-1)(p^8-1)$ \\ \noalign{\vskip 1.8ex}
 
    $D_4$ &
    \begin{tikzpicture}[coxpic]
      \foreach \i in {0,...,3} {\node[cdot](n\i) at (\i,0){};}
      \node[cdot](u) at (1,0.9){};
      \node[cdot](d) at (1,-0.9){};
      \draw (n0)--(n1)--(n2)--(n3);
      \draw (u)--(n1)--(d);
    \end{tikzpicture}
    & $\frac{|W_{D_4}|}{|W_{E_8}|} p^{10}(p^5-1)(p^8-1)(p^3+1)$ \\ \noalign{\vskip 1.8ex}
 
    $D_4A_1$ &
    \begin{tikzpicture}[coxpic]
      \node[cdot](c) at (0,0){};
      \foreach \j/\ang in {1/150, 2/30, 3/270} {
        \node[cdot](a\j) at (\ang:1){};
        \node[cdot](b\j) at (\ang:2){};
        \draw (c)--(a\j);
        \draw[par] (a\j)--(b\j);
      }
    \end{tikzpicture}
    & $\frac{8}{|W_{E_8}|} p^{11}(p^5-1)(p^8-1)(p^6-1)$ \\ \noalign{\vskip 1.8ex}
 
    $D_6$ &
    \begin{tikzpicture}[coxpic]
      \foreach \i in {0,...,4} {\node[cdot](n\i) at (\i,0){};}
      \draw[par] (n0)--(n1);
      \draw (n1)--(n2)--(n3);
      \draw[par] (n3)--(n4);
    \end{tikzpicture}
    &  $\frac{4}{|W_{E_8}|} p^{12}(p^5-1)(p^8-1)(p^6-1)(p^2+\left(\frac{-1}{p}\right)) $\\ \noalign{\vskip 1.8ex}
 
    $E_7$ &
    \begin{tikzpicture}[coxpic]
      \foreach \i in {0,...,2} {\node[cdot](n\i) at (\i,0){};}
      \draw[par] (n0)--(n1);
      \draw (n1)--(n2);
    \end{tikzpicture}
    & $\frac{2}{|W_{E_8}|} p^{12}(p^5-1)(p^8-1)(p^6-1)(p^4-1)$ \\ \noalign{\vskip 1.8ex}

    \bottomrule
  \end{tabular}
\label{HE8normalizers}
\caption{The Coxeter diagrams of $W_{I^\perp}$, together with the values of $\frac{c_X}{c_Y}$} appearing in theorem \ref{Main theorem 2}.
\end{figure}

\subsection{The lattice $A_1\oplus H\oplus E_8^2$}
Let $L=A_1\oplus H\oplus E_8^2$. This lattice, together with its reflection subgroup is described in great detail in \cite{alexeev2023stablepaircompactificationmoduli}. We have $\disc(L)=-2$, and $O^+(L)=W_D\rtimes S_3$, where $D$ is the diagram pictured below. There are $10$  $W_D$-orbits of isotropic lines in $L$, corresponding to the maximal affine subdiagrams of types $\tilde{A}_{17}, \tilde{D}_{10}\tilde{E}_7, \tilde{A}_1\tilde{E}_8^2$ and $\tilde{A}_1\tilde{D}_{16}$, also pictured below.

\begin{figure}[htbp]
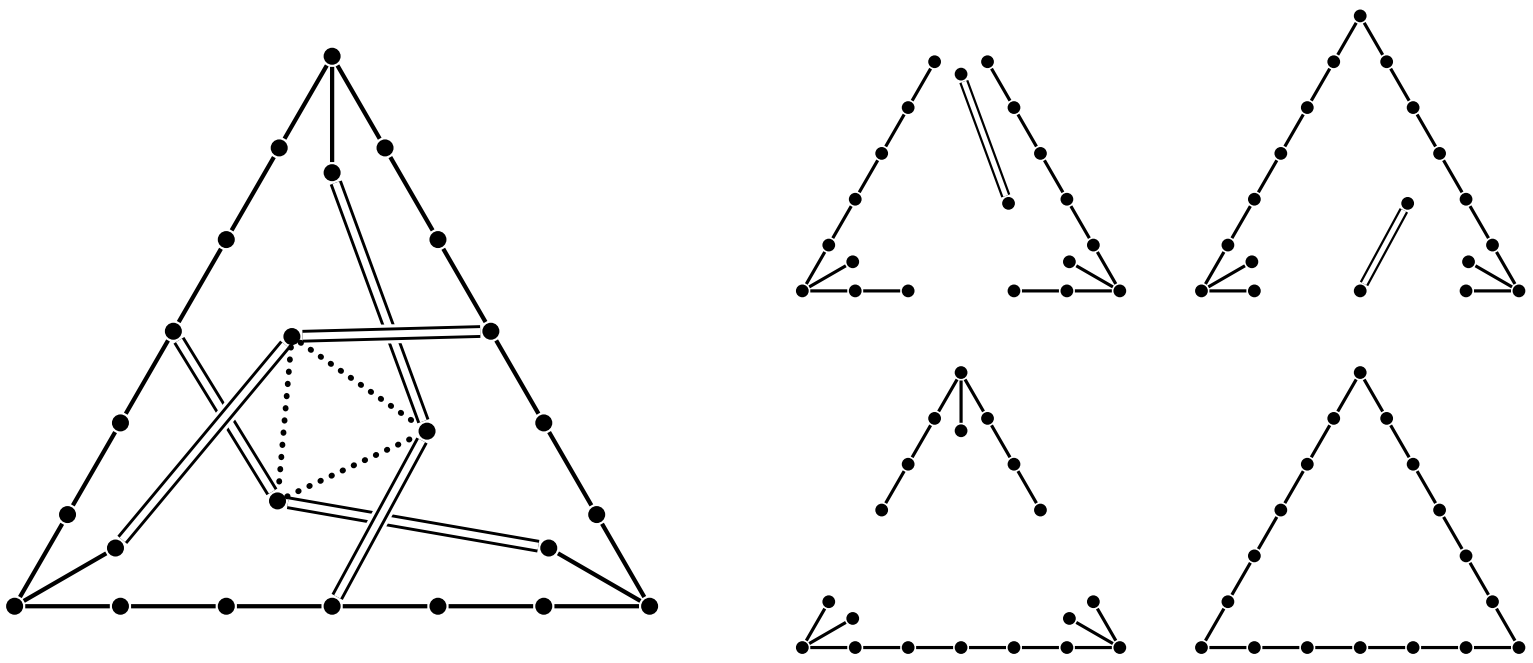

  \centering
  \begin{tabular}{@{}c@{\hspace{8mm}}c@{}}
  \cxd[7mm]{%
    \path[use as bounding box] (-3.200,-1.932) rectangle (3.200,3.664);
    \node[cdot](v1) at (1.000,1.732){};
    \node[cdot](v2) at (0.000,2.364){};
    \node[cdot](v3) at (0.500,2.598){};
    \node[cdot](v4) at (0.000,3.464){};
    \node[cdot](v5) at (-0.500,2.598){};
    \node[cdot](v6) at (-1.000,1.732){};
    \node[cdot](v7) at (-1.500,0.866){};
    \node[cdot](v8) at (-2.000,-0.000){};
    \node[cdot](v9) at (-2.500,-0.866){};
    \node[cdot](v10) at (2.000,-0.000){};
    \node[cdot](v11) at (2.047,-1.182){};
    \node[cdot](v12) at (2.500,-0.866){};
    \node[cdot](v13) at (3.000,-1.732){};
    \node[cdot](v14) at (2.000,-1.732){};
    \node[cdot](v15) at (1.000,-1.732){};
    \node[cdot](v16) at (0.000,-1.732){};
    \node[cdot](v17) at (-1.000,-1.732){};
    \node[cdot](v18) at (-2.000,-1.732){};
    \node[cdot](v19) at (-0.380,0.816){};
    \node[cdot](v20) at (-2.047,-1.182){};
    \node[cdot](v21) at (-3.000,-1.732){};
    \node[cdot](v22) at (1.500,0.866){};
    \node[cdot](v23) at (-0.516,-0.737){};
    \node[cdot](v24) at (0.897,-0.078){};
    \draw (v1)--(v3);
    \draw (v1)--(v22);
    \draw (v2)--(v4);
    \draw (v3)--(v4);
    \draw (v4)--(v5);
    \draw (v5)--(v6);
    \draw (v6)--(v7);
    \draw (v7)--(v8);
    \draw (v8)--(v9);
    \draw (v9)--(v21);
    \draw (v10)--(v12);
    \draw (v10)--(v22);
    \draw (v11)--(v13);
    \draw (v12)--(v13);
    \draw (v13)--(v14);
    \draw (v14)--(v15);
    \draw (v15)--(v16);
    \draw (v16)--(v17);
    \draw (v17)--(v18);
    \draw (v18)--(v21);
    \draw (v20)--(v21);
    \draw[par, bridge] (v2)--(v24);
    \draw[par, bridge] (v7)--(v23);
    \draw[par, bridge] (v11)--(v23);
    \draw[par, bridge] (v16)--(v24);
    \draw[par, bridge] (v19)--(v20);
    \draw[par, bridge] (v19)--(v22);
    \draw[ultra] (v19)--(v23);
    \draw[ultra] (v19)--(v24);
    \draw[ultra] (v23)--(v24);
  }
  &
  \begin{tabular}{@{}c@{\hspace{4mm}}c@{}}
  \cxds[3.5mm]{%
    \path[use as bounding box] (-3.200,-1.932) rectangle (3.200,3.664);
    \node[cdot](v1) at (1.000,1.732){};
    \node[cdot](v2) at (0.000,2.364){};
    \node[cdot](v3) at (0.500,2.598){};
    \node[cdot](v5) at (-0.500,2.598){};
    \node[cdot](v6) at (-1.000,1.732){};
    \node[cdot](v7) at (-1.500,0.866){};
    \node[cdot](v8) at (-2.000,-0.000){};
    \node[cdot](v9) at (-2.500,-0.866){};
    \node[cdot](v10) at (2.000,-0.000){};
    \node[cdot](v11) at (2.047,-1.182){};
    \node[cdot](v12) at (2.500,-0.866){};
    \node[cdot](v13) at (3.000,-1.732){};
    \node[cdot](v14) at (2.000,-1.732){};
    \node[cdot](v15) at (1.000,-1.732){};
    \node[cdot](v17) at (-1.000,-1.732){};
    \node[cdot](v18) at (-2.000,-1.732){};
    \node[cdot](v20) at (-2.047,-1.182){};
    \node[cdot](v21) at (-3.000,-1.732){};
    \node[cdot](v22) at (1.500,0.866){};
    \node[cdot](v24) at (0.897,-0.078){};
    \draw (v1)--(v3);
    \draw (v1)--(v22);
    \draw (v5)--(v6);
    \draw (v6)--(v7);
    \draw (v7)--(v8);
    \draw (v8)--(v9);
    \draw (v9)--(v21);
    \draw (v10)--(v12);
    \draw (v10)--(v22);
    \draw (v11)--(v13);
    \draw (v12)--(v13);
    \draw (v13)--(v14);
    \draw (v14)--(v15);
    \draw (v17)--(v18);
    \draw (v18)--(v21);
    \draw (v20)--(v21);
    \draw[par] (v2)--(v24);
  }
  &
  \cxds[3.5mm]{%
    \path[use as bounding box] (-3.200,-1.932) rectangle (3.200,3.664);
    \node[cdot](v1) at (1.000,1.732){};
    \node[cdot](v3) at (0.500,2.598){};
    \node[cdot](v4) at (0.000,3.464){};
    \node[cdot](v5) at (-0.500,2.598){};
    \node[cdot](v6) at (-1.000,1.732){};
    \node[cdot](v7) at (-1.500,0.866){};
    \node[cdot](v8) at (-2.000,-0.000){};
    \node[cdot](v9) at (-2.500,-0.866){};
    \node[cdot](v10) at (2.000,-0.000){};
    \node[cdot](v11) at (2.047,-1.182){};
    \node[cdot](v12) at (2.500,-0.866){};
    \node[cdot](v13) at (3.000,-1.732){};
    \node[cdot](v14) at (2.000,-1.732){};
    \node[cdot](v16) at (0.000,-1.732){};
    \node[cdot](v18) at (-2.000,-1.732){};
    \node[cdot](v20) at (-2.047,-1.182){};
    \node[cdot](v21) at (-3.000,-1.732){};
    \node[cdot](v22) at (1.500,0.866){};
    \node[cdot](v24) at (0.897,-0.078){};
    \draw (v1)--(v3);
    \draw (v1)--(v22);
    \draw (v3)--(v4);
    \draw (v4)--(v5);
    \draw (v5)--(v6);
    \draw (v6)--(v7);
    \draw (v7)--(v8);
    \draw (v8)--(v9);
    \draw (v9)--(v21);
    \draw (v10)--(v12);
    \draw (v10)--(v22);
    \draw (v11)--(v13);
    \draw (v12)--(v13);
    \draw (v13)--(v14);
    \draw (v18)--(v21);
    \draw (v20)--(v21);
    \draw[par] (v16)--(v24);
  } \\ \noalign{\vspace{4mm}}
  \cxds[3.5mm]{%
    \path[use as bounding box] (-3.200,-1.932) rectangle (3.200,3.664);
    \node[cdot](v1) at (1.000,1.732){};
    \node[cdot](v2) at (0.000,2.364){};
    \node[cdot](v3) at (0.500,2.598){};
    \node[cdot](v4) at (0.000,3.464){};
    \node[cdot](v5) at (-0.500,2.598){};
    \node[cdot](v6) at (-1.000,1.732){};
    \node[cdot](v7) at (-1.500,0.866){};
    \node[cdot](v9) at (-2.500,-0.866){};
    \node[cdot](v11) at (2.047,-1.182){};
    \node[cdot](v12) at (2.500,-0.866){};
    \node[cdot](v13) at (3.000,-1.732){};
    \node[cdot](v14) at (2.000,-1.732){};
    \node[cdot](v15) at (1.000,-1.732){};
    \node[cdot](v16) at (0.000,-1.732){};
    \node[cdot](v17) at (-1.000,-1.732){};
    \node[cdot](v18) at (-2.000,-1.732){};
    \node[cdot](v20) at (-2.047,-1.182){};
    \node[cdot](v21) at (-3.000,-1.732){};
    \node[cdot](v22) at (1.500,0.866){};
    \draw (v1)--(v3);
    \draw (v1)--(v22);
    \draw (v2)--(v4);
    \draw (v3)--(v4);
    \draw (v4)--(v5);
    \draw (v5)--(v6);
    \draw (v6)--(v7);
    \draw (v9)--(v21);
    \draw (v11)--(v13);
    \draw (v12)--(v13);
    \draw (v13)--(v14);
    \draw (v14)--(v15);
    \draw (v15)--(v16);
    \draw (v16)--(v17);
    \draw (v17)--(v18);
    \draw (v18)--(v21);
    \draw (v20)--(v21);
  }
  &
  \cxds[3.5mm]{%
    \path[use as bounding box] (-3.200,-1.932) rectangle (3.200,3.664);
    \node[cdot](v1) at (1.000,1.732){};
    \node[cdot](v3) at (0.500,2.598){};
    \node[cdot](v4) at (0.000,3.464){};
    \node[cdot](v5) at (-0.500,2.598){};
    \node[cdot](v6) at (-1.000,1.732){};
    \node[cdot](v7) at (-1.500,0.866){};
    \node[cdot](v8) at (-2.000,-0.000){};
    \node[cdot](v9) at (-2.500,-0.866){};
    \node[cdot](v10) at (2.000,-0.000){};
    \node[cdot](v12) at (2.500,-0.866){};
    \node[cdot](v13) at (3.000,-1.732){};
    \node[cdot](v14) at (2.000,-1.732){};
    \node[cdot](v15) at (1.000,-1.732){};
    \node[cdot](v16) at (0.000,-1.732){};
    \node[cdot](v17) at (-1.000,-1.732){};
    \node[cdot](v18) at (-2.000,-1.732){};
    \node[cdot](v21) at (-3.000,-1.732){};
    \node[cdot](v22) at (1.500,0.866){};
    \draw (v1)--(v3);
    \draw (v1)--(v22);
    \draw (v3)--(v4);
    \draw (v4)--(v5);
    \draw (v5)--(v6);
    \draw (v6)--(v7);
    \draw (v7)--(v8);
    \draw (v8)--(v9);
    \draw (v9)--(v21);
    \draw (v10)--(v12);
    \draw (v10)--(v22);
    \draw (v12)--(v13);
    \draw (v13)--(v14);
    \draw (v14)--(v15);
    \draw (v15)--(v16);
    \draw (v16)--(v17);
    \draw (v17)--(v18);
    \draw (v18)--(v21);
  }
  \end{tabular}
  \end{tabular}
\caption{The Coxeter diagram $D$ of the reflection group associated to the lattice $L=A_1\oplus H\oplus E_8^2$, together with the maximal affine subdiagrams of types $ \tilde{A}_1\tilde{E}_8^2, \tilde{A}_1\tilde{D}_{16}, \tilde{D}_{10}\tilde{E}_7$, and $\tilde{A}_{17}$ respectively.}
\label{A1HE8E8}
\end{figure}

Choosing spherical subdiagrams and applying Theorem \ref{lower bound}, we get the lower bounds listed in Figure \ref{table A1HE8E8}.
We used the following spherical subdiagrams: For $\tilde{A}_{17}$, we removed the bottom right corner. For $\tilde{D}_{10}\tilde{E}_7$, we removed the two outer vertices on the right face of the triangle. For $\tilde{A}_1\tilde{E}_8^2$ we used the two $E_8$ subdiagrams together with the interior vertex of $\tilde{A}_1$. Finally, for $\tilde{A}_1\tilde{D}_{16}$, we used one of the $D_{16}$ subdiagrams together with the interior vertex of $\tilde{A}_1$. The rows of the following table give the values of $|\mathcal{I}_{P}^k(\tilde{P}, D)|$. Note that choosing different spherical subdiagrams may give different results.

\begin{figure}[htbp]
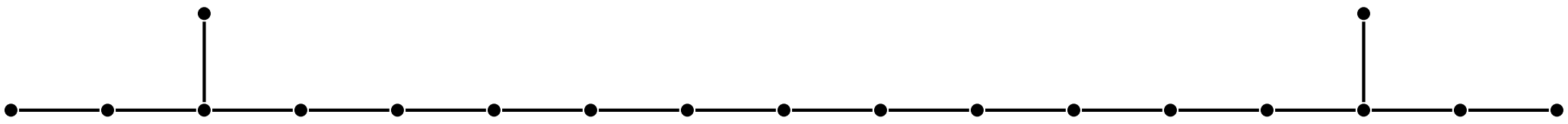

  \centering
  \begin{tabular}{@{}c@{\hspace{7mm}}c@{\hspace{3mm}}c@{}}
  \cxd[4.2mm]{%
    \path[use as bounding box] (-0.200,-0.200) rectangle (30,2.200);
    \node[cdot](u1) at (0.000,0.000){};
    \node[cdot](u2) at (4.000,2.000){};
    \node[cdot](u3) at (2.000,0.000){};
    \node[cdot](u4) at (4.000,0.000){};
    \node[cdot](u5) at (6.000,0.000){};
    \node[cdot](u6) at (8.000,0.000){};
    \node[cdot](u7) at (10.000,0.000){};
    \node[cdot](u8) at (12.000,0.000){};
    \node[cdot](u9) at (14.000,0.000){};
    \node[cdot](u10) at (16.000,0.000){};

    \node[cdot](u11) at (18.000,0.000){};
    \node[cdot](u19) at (28.000,2.000){};
    \node[cdot](u12) at (20.000,0.000){};
    \node[cdot](u13) at (22.000,0.000){};
    \node[cdot](u14) at (24.000,0.000){};
    \node[cdot](u15) at (26.000,0.000){};
    \node[cdot](u16) at (28.000,0.000){};
    \node[cdot](u17) at (30.000,0.000){};
    \node[cdot](u18) at (32.000,0.000){};

    \draw (u1)--(u3);
    \draw (u2)--(u4);
    \draw (u3)--(u4);
    \draw (u4)--(u5);
    \draw (u5)--(u6);
    \draw (u6)--(u7);
    \draw (u7)--(u8);
    \draw (u8)--(u9);
    \draw (u9)--(u10);
    \draw (u10)--(u11);
    \draw (u11)--(u12);
    \draw (u12)--(u13);
    \draw (u13)--(u14);
    \draw (u14)--(u15);
    \draw (u15)--(u16);
    \draw (u16)--(u17);
    \draw (u17)--(u18);
    \draw (u16)--(u19);
  }
  \end{tabular}
  \caption{The Coxeter diagram of the reflection group of
    $ H\oplus E_8$.}
  \label{HE8E8}
\end{figure}

In particular, we have the following Lemma:
\begin{Lem}
  For any prime $p\geq 3$ set $\Gamma=\Gamma[p]\cap W_D$. Then, for any $k\leq 17$, there is a nonzero Coxeter cycle $[Y_I]$ in $H^k(X_\Gamma;\QQ)$.
\end{Lem}
We conclude with an application of Theorem \ref{Main theorem 2}. Let $r\in D$ be one of the vertices in the central dotted triangle in the Coxeter diagram $D$ pictured in figure \ref{A1HE8E8}. Then, the reflection part of the normalizer of $W_r=\langle s_r\rangle$ in $W_D$ is the reflection group associated to the even unimodular lattice $II_{19, 1}=H\oplus E_8^2$. The Coxeter diagram of this group is pictured in figure \ref{HE8E8} (see also Theorem $27.2.1$ in \cite{Conway-Sloane}).
This diagram has two maximal affine subdiagrams  $\tilde{E}_8^2$ and $\tilde{D}_{16}$, which are of $\tilde{A}_1\tilde{E}_8^2$-type and of $\tilde{A_1}\tilde{D}_{16}$-type, respectively. Applying Theorem \ref{Main theorem 2}, for $\tilde{P}=\tilde{E}_8^2$, we get the lower bound 
\[b_1(X_{\Gamma[p]})\geq \frac{1}{2}\cdot p^3(p^4+1).\]
\begin{figure}
  \centering
\begin{tabular}{||c | c | c | c | c||}
\hline
& & & & \\[-2ex]
 rank($I$) & $\tilde{A}_{17}$ &  $\tilde{D}_{10}\tilde{E}_7$ & $\tilde{A}_1\tilde{E}_8^2$ & $\tilde{A}_1\tilde{D}_{16}$\\ 
 \hline\hline
 1 & 17  & 0 & 1 & 1\\ 
 \hline
 2 & 120 & 0 & 0 & 16\\
 \hline
 3 & 455 & 0 & 0 & 0\\
 \hline
 4 & 1001 & 2 & 2 & 1\\
 \hline
 5 & 1287 & 2 & 2 & 1\\
 \hline
 6 &  924 & 4 & 2 & 12\\ 
 \hline
 7 & 330 & 15 & 4 & 1\\
 \hline
 8 & 45 & 6 & 5 & 10\\
 \hline
 9 & 1 & 6 & 3 & 1\\
 \hline
 10 & 0 & 12& 18 & 8\\
 \hline
 11 & 0  & 15 & 46 & 1\\ 
 \hline
 12 & 0 & 28 & 47 & 6\\
 \hline
 13 & 0 & 7 & 5 & 1\\
 \hline
 14 & 0 & 10 & 9 & 4\\
 \hline
 15 & 0 & 4 & 5 & 1\\
 \hline
 16 & 0  & 2 & 3 & 2\\ 
 \hline
 17 & 0 &1 &1 & 1\\ [1ex] 
 \hline
\end{tabular}
\caption{The lower bounds obtained by applying Theorem \ref{lower bound} to the cusps associated to the maximal affine subdiagrams $\tilde{P}\subset D$. The $k$'th entry in each column gives the number  $|\mathcal{I}_{P}^k(\tilde{P}, D)|$ of isolated rank $k$ subdiagrams of $\tilde{P}$ contained in $P$.}
\label{table A1HE8E8}
\end{figure}

\printbibliography

@book{Humphreys_1990, place={Cambridge}, series={Cambridge Studies in Advanced Mathematics}, title={Reflection Groups and Coxeter Groups}, publisher={Cambridge University Press}, author={Humphreys, James E.}, year={1990}, collection={Cambridge Studies in Advanced Mathematics}}

@article{Brink1999,
author={Brink, Brigitte
and Howlett, Robert B.},
title={Normalizers of parabolic subgroups in Coxeter groups},
journal={Inventiones mathematicae},
year={1999},
month={Apr},
day={01},
volume={136},
number={2},
pages={323-351},
issn={1432-1297},
doi={10.1007/s002220050312},
url={https://doi.org/10.1007/s002220050312}
}

@incollection{Kneser1966,
  author    = {Kneser, Martin},
  title     = {Strong approximation},
  booktitle = {Algebraic Groups and Discontinuous Subgroups},
  series    = {Proc. Sympos. Pure Math.},
  volume    = {9},
  pages     = {187--196},
  publisher = {American Mathematical Society},
  address   = {Providence, R.I.},
  year      = {1966}
}

@article{Borel-Serre,
  author = {Borel, A. and Serre, J.-P.},
  journal = {Commentarii Mathematici Helvetici},
  pages = {436--483},
  title = {Corners and Arithmetic Groups},
  url = {https://eudml.org/doc/139559},
  volume = {48},
  year = {1973}
}

@misc{funke-millson1,
      title={Boundary behavior of special cohomology classes arising from the Weil representation}, 
      author={Jens Funke and John Millson},
      year={2011},
      eprint={0811.0856},
      archivePrefix={arXiv},
      primaryClass={math.NT},
      url={https://arxiv.org/abs/0811.0856}, 
}

@article{Vinbergexamples,
  title={SOME EXAMPLES OF CRYSTALLOGRAPHIC GROUPS IN LOBACEVSKIĬ SPACES},
  author={Ernest Borisovich Vinberg},
  journal={Mathematics of The Ussr-sbornik},
  year={1969},
  volume={7},
  pages={617-622},
  url={https://api.semanticscholar.org/CorpusID:121172942}
}

@incollection{Vinberg1975,
  author    = {Vinberg, {\`E}. B.},
  title     = {Some arithmetical discrete groups in Loba{\v{c}}evski{\u{i}} spaces},
  booktitle = {Discrete Subgroups of Lie Groups and Applications to Moduli (Papers Presented at the Bombay Colloquium, 1973)},
  publisher = {Oxford University Press},
  address   = {Bombay},
  year      = {1975},
  pages     = {323--348}
}

@article{xue1992betti,
  author  = {Xue, X.},
  title   = {On the Betti Numbers of a Hyperbolic Manifold},
  journal = {Geometric and Functional Analysis},
  volume  = {2},
  number  = {1},
  pages   = {126--136},
  year    = {1992},
  doi     = {10.1007/BF01895709},
  url     = {https://link.springer.com/article/10.1007/BF01895709}
}

@book{kobayashi,
  author    = {Shoshichi Kobayashi},
  title     = {Transformation Groups in Differential Geometry},
  series    = {Classics in Mathematics},
  volume    = {70},
  publisher = {Springer-Verlag},
  address   = {Berlin, Heidelberg},
  year      = {1995},
  isbn      = {3-540-58659-8},
  doi       = {10.1007/978-3-642-61981-6}
}

@book{helgason,
  author    = {Helgason, Sigurdur},
  title     = {Differential Geometry, Lie Groups, and Symmetric Spaces},
  series    = {Graduate Studies in Mathematics},
  volume    = {34},
  publisher = {American Mathematical Society},
  address   = {Providence, RI},
  year      = {2001},
  isbn      = {978-0-8218-2848-9}
}

@book{cassels1978rational,
  author    = {Cassels, John William Scott},
  title     = {Rational Quadratic Forms},
  series    = {London Mathematical Society Monographs},
  volume    = {13},
  publisher = {Academic Press},
  address   = {London, New York},
  year      = {1978},
  pages     = {xvi + 413},
  isbn      = {0-12-163260-1}
}

@article{Reimann_2025,
   title={Involutions in Coxeter groups},
   volume={28},
   ISSN={1572-9079},
   url={http://dx.doi.org/10.1007/s10468-025-10332-x},
   DOI={10.1007/s10468-025-10332-x},
   number={2},
   journal={Algebras and Representation Theory},
   publisher={Springer Science and Business Media LLC},
   author={Reimann, Anna and Santos Rego, Yuri and Schwer, Petra and Varghese, Olga},
   year={2025},
   month=Apr, pages={647–667} }

@book{Conway-Sloane,
author = {Conway, J. H. and Sloane, N. J. A. and Bannai, E.},
title = {Sphere-packings, lattices, and groups},
year = {1987},
isbn = {038796617X},
publisher = {Springer-Verlag},
address = {Berlin, Heidelberg}
}

@article{Rohlfs-Schwermer,
 ISSN = {08940347, 10886834},
 URL = {http://www.jstor.org/stable/2152782},
 author = {Jürgen Rohlfs and Joachim Schwermer},
 journal = {Journal of the American Mathematical Society},
 number = {3},
 pages = {755--778},
 publisher = {American Mathematical Society},
 title = {Intersection Numbers of Special Cycles},
 urldate = {2026-09-08},
 volume = {6},
 year = {1993}
}

@book{Serre97,
author = {Serre,Jean-Pierre},
address = {Berlin Paris New York [etc},
booktitle = {Galois cohomology},
isbn = {3-540-61990-9},
language = {eng},
publisher = {Springer},
title = {Galois cohomology / Jean-Pierre Serre ; translated from the French by Patrick Ion},
year = {1997},
}

@article{Millson-Raghunathan,
author = {Millson, John and Raghunathan, Madabusi},
year = {1981},
month = {05},
pages = {},
title = {Geometric construction of cohomology for arithmetic groups I},
volume = {90},
journal = {Proceedings of the Indian Academy of Sciences - Mathematical Sciences},
doi = {10.1007/BF02837282}
}

@article{Millson-betti,
 ISSN = {0003486X, 19398980},
 URL = {http://www.jstor.org/stable/1971046},
 author = {John J. Millson},
 journal = {Annals of Mathematics},
 number = {2},
 pages = {235--247},
 publisher = {[Annals of Mathematics, Trustees of Princeton University on Behalf of the Annals of Mathematics, Mathematics Department, Princeton University]},
 title = {On the First Betti Number of a Constant Negatively Curved Manifold},
 urldate = {2026-09-09},
 volume = {104},
 year = {1976}
}

@article{Funke-Millson,
  title={Cycles in hyperbolic manifolds of non-compact type and Fourier coefficients of Siegel modular forms},
  author={Jens Funke and John Millson},
  journal={manuscripta mathematica},
  year={2001},
  volume={107},
  pages={409-449},
  url={https://api.semanticscholar.org/CorpusID:17466405}
}

@book{Scattone,
publisher = {American Mathematical Soc.},
series = {Memoirs of the American Mathematical Society 374 = Vol. 70,2},
title = {On the compactification of moduli spaces for algebraic K 3 surfaces},
year = {1987},
author = {Scattone, Francesco},
address = {Providence, RI},
isbn = {0821824376},
}

@misc{alexeev2023stablepaircompactificationmoduli,
      title={Stable pair compactification of moduli of K3 surfaces of degree 2}, 
      author={Valery Alexeev and Philip Engel and Alan Thompson},
      year={2023},
      eprint={1903.09742},
      archivePrefix={arXiv},
      primaryClass={math.AG},
      url={https://arxiv.org/abs/1903.09742}, 
}

\end{document}